\documentclass[11pt]{article}

\usepackage[T1]{fontenc}
\usepackage[utf8]{inputenc}
\usepackage{lmodern}
\usepackage[margin=1in]{geometry}
\usepackage{amsmath,amssymb,amsthm}
\usepackage{mathtools}
\usepackage{microtype}
\usepackage{xcolor}
\usepackage{enumitem}
\setlist{topsep=4pt,itemsep=1pt,parsep=0pt,partopsep=0pt}
\usepackage{titling}
\postauthor{\end{tabular}\par\end{center}\vspace{-2.5em}}
\predate{}
\postdate{}
\usepackage{etoolbox}
\apptocmd{\thebibliography}{\setlength{\itemsep}{2pt}\setlength{\parsep}{0pt}}{}{}
\usepackage{graphicx}
\usepackage{booktabs,tabularx,array}
\usepackage[hidelinks]{hyperref}
\usepackage[capitalise,noabbrev]{cleveref}

\numberwithin{equation}{section}
\newtheorem{theorem}{Theorem}[section]
\newtheorem{lemma}[theorem]{Lemma}
\newtheorem{corollary}[theorem]{Corollary}
\newtheorem{proposition}[theorem]{Proposition}
\theoremstyle{definition}
\newtheorem{definition}[theorem]{Definition}

\newcommand{\R}{\mathbb{R}}
\newcommand{\C}{\mathbb{C}}
\newcommand{\tr}{\operatorname{tr}}
\newcommand{\re}{\operatorname{Re}}
\newcommand{\X}{\mathcal{X}}
\newcommand{\Tr}{\mathsf{T}}
\newcommand{\dd}{\mathrm{d}}
\newcommand{\defn}[1]{\emph{#1}}
\definecolor{okgreen}{HTML}{1B7F3B}
\definecolor{badred}{HTML}{B3261E}
\newcommand{\PC}{\textup{(PC)}}

\title{\textbf{A propagation condition for uniform\\ boundary observability of semi-discrete\\
wave equations in one dimension}}
\author{Ahmet Kaan Ayd{\i}n\thanks{Department of Mathematics and Statistics, University of Maryland, Baltimore County, Baltimore, MD 21250, USA (\href{mailto:aaydin1@umbc.edu}{\texttt{aaydin1@umbc.edu}}).}}
\date{}

\hypersetup{
  pdftitle={A propagation condition for uniform boundary observability of semi-discrete wave equations in one dimension},
  pdfauthor={Ahmet Kaan Ayd{\i}n}
}

\begin{document}

\maketitle

\begin{abstract}
We study which space semi-discretizations of the one-dimensional wave equation are uniformly observable from the boundary when the mesh is refined. We take a nodal approach that considers schemes with one repeated cell, and we prove general theorems based on a propagation condition \PC\ on this cell. If \PC\ holds, waves cross every mesh without reflection, and the scheme is uniformly observable on any mesh. If it fails, the observability constant grows at least exponentially on uniform meshes. Under \PC\ we also prove a two-sided inequality for the energy of the last cell on regular meshes, which allows more general observation designs. To show the power of the method, we apply it to Gauss collocation and finite elements of arbitrary order. We show that Gauss collocation is uniformly observable at every order, while finite elements with the consistent mass and spectral elements are not uniformly observable at any degree.
\end{abstract}



\section{Introduction}\label{sec:intro}
Consider the wave equation on an interval,
\begin{equation}\label{eq:wave}
\ddot w=w''\quad\text{for }0<x<1,\qquad w(0,t)=0,
\end{equation}
where a dot denotes the derivative in time $t$ and a prime the derivative in space $x$. At the right end we consider the Dirichlet--Neumann (D--N) or the Dirichlet--Dirichlet (D--D) condition,
\begin{equation}\label{eq:wave-boundary}
w'(1,t)=0\quad\text{(D--N)}\qquad\text{or}\qquad w(1,t)=0\quad\text{(D--D)} .  
\end{equation}
In both cases the energy is conserved and given by
\begin{equation}\label{eq:intro-energy}
E=\frac12\int_0^1\left(|w'|^2+|\dot w|^2\right)\,\dd x .
\end{equation}
The boundary observability inequality states that this energy can be recovered from one boundary value observed during a time $T$,
\begin{equation}\label{eq:intro-obs}
E\le C(T)\int_0^T|\dot w(1,t)|^2\,\dd t\ \ \text{(D--N)}\quad\text{or}\quad
E\le C(T)\int_0^T|w'(1,t)|^2\,\dd t\ \ \text{(D--D)} ,
\end{equation}
which is known to fail for $T<2$ and to hold for every $T>2$ with a constant $C(T)\le1/(2(T-2))$ \cite{Lio88,Zua05}. The time $2$ is the time that a wave needs to cross the interval twice. By duality the inequality is equivalent to exact controllability in the time $T$ by a control at the right end. We consider semi-discretizations of this problem in space on a mesh with $N+1$ cells, $N\in\mathbb N$, and write $C_N(T)$ for the best constant in the analogue of \eqref{eq:intro-obs}. A family of schemes is called \emph{uniformly observable} if, for some $T>0$,
\begin{equation}
  \label{eq:intro-obs-disc}
  \sup_NC_N(T)<\infty .
\end{equation}
It is known that common schemes such as finite differences \cite{IZ99,Mic02} and finite elements \cite{GLL90,IZ99} do not retain uniform observability. The reason is that the group velocity of the high-frequency numerical waves, which is the speed of a wave packet \cite{Tre82}, tends to zero, and such a packet does not reach the boundary in the time $T$ \cite{EZ13,Zua05}. Several remedies have been developed for these schemes, such as filtering out the slow waves \cite{IZ99,LR19,Mic02}, using a two-grid condition \cite{IZ09,LM08,NZ04}, adding numerical viscosity \cite{Mic08,TZ03,TZ07}, or refining the mesh toward the observed boundary \cite{EMZ16}. For several higher-order methods the analysis also uses filtering \cite{LW26,MZ12,MZ14,Xu16} or added dissipation \cite{DIM24}. We do not use filtering in this paper. Another approach is to design schemes that are uniformly observable without such a remedy. In one dimension the most common of these schemes coincide. The mixed finite element method \cite{CM06} is the box scheme \cite{FR04,FR06}, which is Gauss collocation in space with one stage \cite{FR06,MRS14} and also the order-reduction finite difference (ORFD) scheme of \cite{LG20}. This scheme has been studied on nonuniform meshes \cite{Erv10}, in two space dimensions \cite{CMM08,Oze26}, in any number of space dimensions \cite{Mun26}, with a potential \cite{CM25,LG25} and with boundary damping \cite{BIW91,DMM23,GH26}. While each of these results treats one scheme, we establish a condition on one cell that decides uniform observability for a whole class of schemes.

We consider schemes that repeat one cell on the whole mesh, and we call it a nodal cell if it is reversible in time, has a positive energy and is consistent with the wave equation (\cref{def:nodal}). The cell satisfies the \emph{propagation condition} \PC\ if waves of every real frequency propagate through it and no wave is trapped inside it (\cref{def:dispersion}). Our main idea is that \PC\ determines how waves travel through the whole mesh, so that
\[
\begin{array}{@{}c@{}}\text{\PC\ on}\\ \text{one cell}\end{array}
\ \xRightarrow{\text{Prop.~\ref{prop:noreflection}}}\ \begin{array}{@{}c@{}}\text{no reflection}\\ \text{on any mesh}\end{array}
\ \xRightarrow{\text{Lem.~\ref{lem:modes}}}\ \begin{array}{@{}c@{}}\text{gap between}\\ \text{the modes}\end{array}
\ \xRightarrow{\text{Thm.~\ref{thm:pos}}}\ \begin{array}{@{}c@{}}\text{uniform}\\ \text{observability}\end{array} .
\]
Under \PC\ each cell transmits the two traveling waves independently without reflections. Frank and Reich \cite{FR04,FR06} showed this for A-stable symmetric Runge--Kutta methods in space, and here it follows from \PC\ for every nodal cell. The frequencies of the modes are then separated by a gap that depends on the minimal group velocity, which leads to uniform observability. Our main results are the following.
\begin{itemize}[leftmargin=*]
\item \textbf{\cref{thm:pos}. }If \PC\ holds, the scheme is uniformly observable on any mesh with the standard boundary observation.
\item \textbf{\cref{thm:reverse}. }If \PC\ holds, the scheme is uniformly observable and satisfies a uniform reverse inequality on regular meshes with an observation based on the energy of the last cell. Such a reverse inequality is not possible with the standard observation.
\item \textbf{\cref{thm:fail}.} If \PC\ fails and all modes of the scheme are considered, the observability constant grows at least exponentially in the number of cells on uniform meshes for any linear observation of the last cell.
\end{itemize}
Combining these results leads to the classification of schemes in \cref{cor:classification}. Since \PC\ is a condition on one cell, it can be checked without considering the mesh or the boundary conditions. We do this for finite differences, finite elements and Gauss collocation, and \cref{tab:known} summarizes the conclusions together with earlier results. In particular, Gauss collocation satisfies \PC\ at every order, while finite elements with the consistent mass and spectral elements do not satisfy it at any degree.

The paper is organized as follows. \Cref{sec:setting} defines the nodal cell and \PC, and \cref{sec:results} states the main results. We apply them to specific schemes in \cref{sec:known} and prove them in \cref{sec:proofs}. \Cref{sec:numerics} illustrates the results with numerical experiments, and \cref{sec:conclusion} concludes the paper.

\section{The semi-discrete system and its dispersion relation}\label{sec:setting}

In the variables $u=w'$ and $v=\dot w$ the wave equation \eqref{eq:wave} becomes the first-order system
\begin{equation}\label{eq:system}
\dot u=v',\qquad \dot v=u'\qquad\text{for }0<x<1 .
\end{equation}
The left end gives $v(0,t)=0$ in both cases. The right end gives $u(1,t)=0$ under D--N and $v(1,t)=0$ under D--D. Under D--D, the displacement conditions also give $\int_0^1 u(x,t)\,\dd x=w(1,t)-w(0,t)=0$. The standard boundary observation $y$ is the other value at $x=1$, which the boundary condition leaves free,
\begin{equation}\label{eq:cont-output}
y(t)=v(1,t)\quad\text{(D--N)},\qquad y(t)=u(1,t)\quad\text{(D--D)}.
\end{equation}
The energy \eqref{eq:intro-energy} becomes $E=\frac12\int_0^1(u^2+v^2)\,\dd x$, and the observability inequality \eqref{eq:intro-obs} with the bound $C(T)\le1/(2(T-2))$ becomes
\begin{equation}\label{eq:cont-obs}
E\le\frac{1}{2\,(T-2)}\int_0^T|y(t)|^2\,\dd t\qquad\text{for every }T>2 .
\end{equation}
Our aim is to decide which semi-discretizations of \eqref{eq:system} keep an inequality of the form \eqref{eq:cont-obs} with a constant that does not depend on the mesh.

We discretize the system \eqref{eq:system} in space and keep the time continuous. For this we divide the interval $[0,1]$ into $N+1$ cells by a mesh with the nodes
\[
0=x_0<x_1<\dots<x_{N+1}=1 .
\]
Cell $j$ is the interval between two neighboring nodes, and $h_j$ is its width,
\[
\text{cell } j=[x_j,x_{j+1}],\qquad h_j=x_{j+1}-x_j,\qquad j=0,\dots,N .
\]
The mesh is \emph{uniform} if all cells have the same width $h=1/(N+1)$. Each node carries two unknowns, which approximate $u$ and $v$ at that node,
\[
z_j(t)=\left(u_j(t),\,v_j(t)\right),\qquad j=0,\dots,N+1 .
\]

\begin{definition}\label{def:nodal}
Let $\mathbf s_j(t)\in\R^n$ collect $z_j$, $z_{j+1}$ and any interior unknowns of cell $j$. A \defn{nodal cell} is a system of equations
\begin{equation}\label{eq:cell}
A\,\mathbf s_j+h_j\,B\,\dot{\mathbf s}_j=0,
\qquad A,B\in\R^{(n-2)\times n},
\end{equation}
where $A$ and $B$ do not depend on $j$ or on the mesh, with the following three properties.
\begin{itemize}[leftmargin=*]
\item \textbf{Reversible.}
There is a linear map $\Tr$ of $\R^n$ with $\Tr^2=I$ that keeps $u_j$ and $u_{j+1}$ and changes the sign of $v_j$ and $v_{j+1}$, such that $\Tr\,\mathbf s(-t)$ solves \eqref{eq:cell} whenever $\mathbf s(t)$ does.
\item \textbf{Energy.}
There is a real quadratic form $Q$ on $\R^n$, extended to $\C^n$ as a Hermitian form, such that
\begin{align}
&h_j\,\frac{\dd}{\dd t}\,Q(\mathbf s_j)=u_{j+1}v_{j+1}-u_jv_j\quad\text{for every solution of \eqref{eq:cell},}\label{eq:balance}\\
&Q(\mathbf s)>0\quad\text{for every nonzero cell state $\mathbf s$ at every complex $\zeta\neq0$.}\label{eq:positivity}
\end{align}
\item \textbf{Consistent.}
For every $\zeta$ near $0$, each $z_j\in\C^2$ is the left value of exactly one cell state at $\zeta$, and the right value of this state is
\begin{equation}\label{eq:consistent}
z_{j+1}=\left(I+\zeta K+O(\zeta^2)\right)z_j,\qquad K=\begin{pmatrix}0&1\\1&0\end{pmatrix}.
\end{equation}
\end{itemize}
Here a \defn{cell state at $\zeta\in\C$} is a vector $\mathbf s\in\C^n$ with $(A+\zeta B)\mathbf s=0$.
\end{definition}

The first property in \cref{def:nodal} says that the cell is reversible in time, like the wave equation, for which $u=w'$ keeps its sign and $v=\dot w$ changes its sign when the time is reversed. The balance \eqref{eq:balance} is the discrete form of an identity that holds for the system \eqref{eq:system},
\[
\frac{\dd}{\dd t}\int_{x_j}^{x_{j+1}}\frac12\left(u^2+v^2\right)\,\dd x=u(x_{j+1},t)\,v(x_{j+1},t)-u(x_j,t)\,v(x_j,t) .
\]
We write $Q_j=Q(\mathbf s_j)$. So $h_jQ_j$ is the energy of cell $j$, and the product $uv$ at a node is the signed energy flux there. By \eqref{eq:positivity}, the energy of every nonzero cell state at $\zeta\ne0$ is positive, as it is for every nonzero solution of \eqref{eq:system}. For vectors that are not cell states, $Q$ can be zero or negative. Consistency compares the cell with the wave equation itself. For a solution of \eqref{eq:system} of the form $z(x)\,e^{\zeta t/h}$ the values at two points a distance $h$ apart are related by
\(
z(x+h)=e^{\zeta K}z(x),
\)
and \eqref{eq:consistent} agrees with this to first order. Finite differences with a wider stencil and discontinuous Galerkin methods are in general not of the form \eqref{eq:cell}, because their neighboring cells are coupled by more values than $u$ and $v$ at the common node.

On each cell, \eqref{eq:cell} discretizes \eqref{eq:system} by combining the endpoint values, any interior unknowns, and their time derivatives. The semi-discrete system consists of these cell equations with either choice of boundary conditions,
\begin{equation}\label{eq:output}
\begin{aligned}
&A\mathbf s_j+h_j B\dot{\mathbf s}_j=0,\qquad j=0,\dots,N,\\
&\text{D--N: }v_0=0,\ u_{N+1}=0,\qquad \text{D--D: }v_0=0,\ v_{N+1}=0.
\end{aligned}
\end{equation}
In each case the standard boundary observation $y$ is the free value at the right endpoint,
\begin{equation}\label{eq:output-y}
\text{D--N: }y=v_{N+1},\qquad \text{D--D: }y=u_{N+1}.
\end{equation}
Let $\X$ be a finite-dimensional real space of solutions of \eqref{eq:output}, invariant under time shifts. We allow this space to depend on the mesh. Its discrete energy is
\begin{equation}\label{eq:energy}
E_h(t)=\sum_{j=0}^{N}h_j\,Q(\mathbf s_j(t)),
\end{equation}
which we assume is positive for every nonzero solution in $\X$. Summing the cell balances \eqref{eq:balance} cancels the interior fluxes, so $\dot E_h=u_{N+1}v_{N+1}-u_0v_0=0$ for either boundary condition in \eqref{eq:output}. For an observation time $T>0$ and a boundary observation $y$, the discrete analogue of \eqref{eq:cont-obs} is
\begin{equation}\label{eq:obs}
E_h(0)\le C_N(T)\int_0^T |y(t)|^2\,\dd t
\qquad\text{for every solution in $\X$.}
\end{equation}
Here $C_N(T)$ is the smallest constant for which \eqref{eq:obs} holds on the given mesh, with $C_N(T)=\infty$ if no finite constant exists. Whether $C_N(T)$ stays bounded when the mesh is refined depends on how waves travel through the nodal cells of \cref{def:nodal}. For a wave packet to reach the observed boundary, the mesh must support propagation at the frequencies in the packet. At frequency $\omega$, a real oscillation has the form $\mathbf s_j(t)=\operatorname{Re}(\mathbf s\,e^{i\omega t})$, where $\mathbf s$ is a cell state at $\zeta=i\Omega$ with $\Omega=\omega h_j$. Adjacent cells share only their common endpoint values, so whether this oscillation travels from cell to cell is decided by the matrix that maps the left values of a cell to its right values.

\begin{definition}\label{def:dispersion}
Consider a nodal cell. Its \defn{transfer matrix} $\Phi(\zeta)$ is the $2\times2$ matrix that maps the left values of a cell state at $\zeta$ to its right values,
\begin{equation}\label{eq:transfer}
z_{j+1}=\Phi(\zeta)\,z_j .
\end{equation}
It is defined at every $\zeta$ without a \defn{trapped mode}, which is a nonzero cell state at $\zeta$ with $z_j=0$. For every real $\Omega$ without a trapped mode at $i\Omega$, the \defn{half-trace} is
\begin{equation}\label{eq:Delta}
\Delta(\Omega)=\frac12\,\tr\Phi(i\Omega) .
\end{equation}
\begin{enumerate}[label=\textup{(\alph*)},leftmargin=*]
\item\label{wave:pc} The cell satisfies the \textbf{\defn{propagation condition} \PC\ }if, for every real $\Omega$, there is no trapped mode at $i\Omega$ and $|\Delta(\Omega)|\le1$.
\item\label{wave:edge} A real frequency $\Omega_e$ without a trapped mode at $i\Omega_e$ is a \defn{band edge} if
\begin{equation}\label{eq:edge}
|\Delta(\Omega_e)|=1,\qquad\Phi(i\Omega_e)\notin\{I,-I\}.
\end{equation}
\end{enumerate}
At a point $\Omega$ with $|\Delta(\Omega)|<1$ the \defn{group velocity}, by which we mean its magnitude, is
\begin{equation}\label{eq:cg}
c_g(\Omega)=\frac{\sqrt{1-\Delta(\Omega)^2}}{|\Delta'(\Omega)|} .
\end{equation}
\end{definition}

These quantities describe how waves travel through the mesh. On a uniform mesh of width $h$, consider a wave with frequency $\omega$ and wavenumber $\kappa$, so that $z_{j+1}=e^{i\kappa h}z_j$ with $z_j\ne0$, and suppose that there is no trapped mode at $i\omega h$. Then $e^{i\kappa h}$ is an eigenvalue of $\Phi(i\omega h)$. The cell is reversible and conserves energy, so the determinant of $\Phi$ is $1$ and the other eigenvalue is $e^{-i\kappa h}$. The two eigenvalues add up to the trace $2\Delta(\omega h)$, and we obtain the dispersion relation
\[
\cos(\kappa h)=\Delta(\omega h) ,
\]
which links the wavenumber of a wave to its frequency. If $|\Delta(\omega h)|\le1$, the wavenumber is real, and the wave keeps its amplitude from cell to cell. If $|\Delta(\omega h)|>1$, no real wavenumber exists, and the wave grows or decays from cell to cell. We call an interval of such frequencies a \emph{stop band}, and \PC\ excludes it. Hence with \PC, waves of every real frequency propagate through the mesh. Where $|\Delta(\omega h)|<1$, differentiating the dispersion relation gives $|\dd\omega/\dd\kappa|=c_g(\omega h)$, so the group velocity \eqref{eq:cg} is the speed of a wave packet with frequencies near $\omega$.
The bound $|\Delta|\le1$ is not enough by itself, because energy can also stay inside a cell. For example, we can add to any nodal cell an oscillator of frequency $1/h_j$ that is not connected to the nodal values, and include its energy in $Q$. The formula for $\Delta$ does not change, but the oscillation is a trapped mode. Its nodal values are zero, so the boundary observation does not see its energy. For this reason \PC\ also excludes trapped modes.

\section{Main results}\label{sec:results}

We first show in \cref{thm:pos} that the condition \PC\ guarantees uniform observability on arbitrary meshes. The reverse inequality bounds the observation by the energy, and \cref{thm:reverse} shows that under \PC\ it can be uniform if we observe the energy of the last cell instead of a boundary value. If \PC\ does not hold, uniform observability fails on uniform meshes by \cref{thm:fail}. Together, \cref{thm:pos,thm:fail} classify the schemes by uniform observability, as stated in \cref{cor:classification}. We prove these results in \cref{sec:proofs}.

\subsection{Uniform observability}\label{sec:positive}

Let the \emph{minimal group velocity} of a nodal cell be\begin{equation}\label{eq:cstar}
c_*=\inf\left\{\,c_g(\Omega)\ :\ \Omega\in\R,\ |\Delta(\Omega)|<1\,\right\}.
\end{equation}A wave of frequency $\omega$ has the scaled frequency $\omega h_j$ in cell $j$ and crosses this cell in the time $h_j/c_g(\omega h_j)$. The slowest average speed at which a wave crosses the whole interval is therefore\begin{equation}\label{eq:cN}
c_N=\inf\left\{\left(\sum_{j=0}^{N}\frac{h_j}{c_g(\omega h_j)}\right)^{-1}\ :\ \omega\in\R,\ |\Delta(\omega h_j)|<1\text{ for all }j\right\},
\end{equation}and we call it the \emph{minimal group velocity of the mesh}. On a uniform mesh all cells are slow at the same frequency, and $c_N=c_*$. The sharpness and failure proofs require $\X$ to contain the high-frequency modes used to test the observability inequality. The frequency zero is left out, because under D--D the static mode $u=1$, $v=0$ solves \eqref{eq:output} but does not come from a displacement that vanishes at both ends.
\begin{enumerate}[label=\textup{(M\arabic*)},leftmargin=*]
\item\label{ass:modes} \textbf{Time-harmonic modes.} $\X$ contains every real time-harmonic solution of \eqref{eq:output} with frequency $\omega\ne0$.
\end{enumerate}

\begin{theorem}[\textbf{uniform observability}]\label{thm:pos}
If a nodal cell satisfies \PC, then $0<c_*\le c_N\le1$ on every mesh.
Moreover, on every mesh and for every $T>2/c_N$, all solutions in $\X$ satisfy
\begin{equation}\label{eq:main-obs}
E_h\le\frac{1}{2\,(c_NT-2)}\int_0^T|y(t)|^2\,\dd t ,
\end{equation}
where $y$ is the standard boundary observation \eqref{eq:output-y} for either boundary condition. Assuming \ref{ass:modes}, if $\max\{h_j\}_{j=0}^N\to0$ and $c_N\to c$ as $N\to\infty$, the observation time is sharp, in particular the constant $C_N(T)\to \infty$ as $N\to\infty$ for every $T<2/c$.
\end{theorem}
The proof of the theorem is presented in Section~\ref{sec:proof-positive}. Note that we keep the $N$-dependence of the observability constant in \eqref{eq:main-obs} only to emphasize the sharp observation time for nonuniform meshes. Cells of different widths can be slow at different frequencies, so $2/c_N$ can be smaller than $2/c_*$. We can replace $c_N$ by $c_*$ in \eqref{eq:main-obs}, which implies uniform observability for every $T>2/c_*$. If $c_*=1$, the inequality \eqref{eq:cont-obs} of the wave equation with the same constant is obtained.
\subsection{The reverse inequality}\label{sec:reverse}
The reverse inequality of \eqref{eq:obs}, 
\begin{equation}\label{eq:reverse}
 \int_0^T|y(t)|^2\,\dd t\le D_N(T)\,E_h(0)\qquad\text{for every solution in $\X$}
\end{equation}
is commonly known as admissibility or hidden regularity \cite[Chapters~1 and~2]{EZ13}. Here $D_N(T)$ is the smallest constant for which it holds on the given mesh. The wave equation satisfies such an inequality for every $T>0$, but a uniform bound can be lost in the discrete system, because $D_N(T)$ can tend to infinity when the mesh is refined. Following \cite[Definition~1.1]{Erv10}, we call a mesh \emph{$M$-regular} if
\[
 \max\{h_j\}_{j=0}^{N}\le M\min\{h_j\}_{j=0}^{N} .
\]
A $1$-regular mesh is uniform. To compare the group velocities in cells of different widths, we define
\begin{equation}\label{eq:rhoM}
 \rho_M=\sup\left\{\frac{c_g(\Omega)}{c_g(s\Omega)}\ :\ \frac1M\le s\le M,\ |\Delta(\Omega)|<1,\ |\Delta(s\Omega)|<1\right\} .
\end{equation}

\begin{theorem}[\textbf{reverse inequality}]\label{thm:reverse}
Consider a nodal cell that satisfies \PC.
\begin{enumerate}[label=\textup{(\alph*)},leftmargin=*]
\item\label{reverse:a} Assume \ref{ass:modes}. For the standard boundary observation there are $d_0>0$, which depends only on the cell, and $N_0$ such that on every mesh with $N\ge N_0$
\begin{equation}\label{eq:reverse-fails}
 D_N(T)\ge d_0\,N^2\,T\qquad\text{for every }T>0 .
\end{equation}
\item\label{reverse:b} Suppose that $Q$ is nonnegative on $\R^n$, and let $M\ge1$. Then $\rho_M$ is finite, and on every $M$-regular mesh and for every $T>0$ all solutions in $\X$ satisfy
\begin{equation}\label{eq:cell-obs}
 \frac{2}{\rho_M}\left(T-\frac{2}{c_N}\right)E_h\ \le\ \int_0^T2\,Q_N(t)\,\dd t\ \le\ 2\rho_M\left(T+\frac{2}{c_N}\right)E_h ,
\end{equation}
where $Q_N$ is the energy density of the last cell.
\end{enumerate}
\end{theorem}
The proof of the theorem is presented in Section~\ref{sec:proof-reverse}. Part \ref{reverse:a} holds because the group velocity is not bounded from above. On a uniform mesh the largest group velocity is of order $N^2$, and so is the number of times that this wave passes the observed end in a unit of time. The upper bound in \eqref{eq:cell-obs} holds for every $T>0$. The lower bound gives observability only for $T>2/c_N$, which is the observation time of \cref{thm:pos}, and for shorter times the left side of \eqref{eq:cell-obs} is not positive. We can replace $c_N$ by $c_*$ in both bounds, so they are uniform for all $M$-regular meshes. The inequality \eqref{eq:cell-obs} also gives a way to design an observation, and we discuss the details in Section~\ref{sec:observations}.

\subsection{Failure of uniform observability}\label{sec:negative}

We now show that the observability constant grows at least exponentially on uniform meshes if \PC\ does not hold.

\begin{theorem}[\textbf{lack of uniform observability}]\label{thm:fail}
Consider a nodal cell that does not satisfy \PC. Assume \ref{ass:modes}, and let $C$ be a real matrix that does not depend on $N$. For the boundary observation $y=C\,\mathbf s_N$ there is $a>0$, which depends only on the cell and on $C$, such that on uniform meshes and for every $T>0$ there is $N_0(T)$ with
\begin{equation}\label{eq:main-fail}
C_N(T)\ge \exp\left(\frac{aN}{1+T}\right)\qquad\text{for all }N\ge N_0(T).
\end{equation}
\end{theorem}

The proof of the theorem is presented in Section~\ref{sec:proof-negative}. If \PC\ does not hold, the cell has a band edge, or it has a trapped mode that gives a solution in the first two cells. At a band edge the group velocity tends to zero, and we combine many slow modes to obtain a solution of unit energy that hardly reaches the boundary within the time $T$. Its observation is exponentially small in $N$. In the second case the solution stays in the first two cells and never reaches the boundary, so its observation is zero. Note that the observation $y$ in \cref{thm:fail} is more general than the standard boundary observation \eqref{eq:output-y}. It can be any fixed linear measurement of the last cell. Together with \cref{thm:pos}, this gives the following classification.

\begin{corollary}[\textbf{classification}]\label{cor:classification}
Assume \ref{ass:modes}, and consider a nodal cell with the standard boundary observation. There is a time $T>0$ for which $C_N(T)$ is uniformly bounded on all meshes if and only if the cell satisfies \PC.
\end{corollary}

\begin{proof}
If \PC\ holds, then \cref{thm:pos} gives a uniform bound on all meshes for every $T>2/c_*$. If \PC\ does not hold, then by \cref{thm:fail} the constant $C_N(T)$ is unbounded for every $T>0$, already on uniform meshes.
\end{proof}

\section{Uniform observability across schemes}\label{sec:known}

We now apply the results of \cref{sec:results} to the common semi-discretizations of the wave equation. For each scheme we write the equations of one cell in the form \eqref{eq:cell}, show that it is a nodal cell, and check the propagation condition \PC. If \PC\ fails, the observability constant grows exponentially on uniform meshes by \cref{thm:fail}, for every $T>0$, both boundary conditions and every fixed linear observation of the last cell. If \PC\ holds with $c_*=1$, then \eqref{eq:main-obs} holds with $c_N=1$ on every mesh, with the same constant as \eqref{eq:cont-obs} for the wave equation. \Cref{tab:known} collects the results of this section and the earlier results on the same schemes. Each result is proven in its own appendix, where we also verify \ref{ass:modes} (\cref{app:theta,app:gauss,sec:proof-mass}).

\begin{table}[!tp]
\centering
\caption{Uniform boundary observability of wave schemes.}\label{tab:known}
\footnotesize
\setlength{\tabcolsep}{4pt}
\renewcommand{\arraystretch}{1.05}
\newcommand{\grouphead}[3]{\multicolumn{3}{@{}l@{}}{\begingroup\setlength{\fboxsep}{3pt}%
\colorbox{#1!9}{\makebox[\dimexpr\linewidth-6pt\relax][l]{\textcolor{#1}{\textbf{#2}}\hspace{.65em}#3}}\endgroup}}
\begin{tabularx}{\linewidth}{@{}>{\raggedright\arraybackslash}p{.29\linewidth}>{\raggedright\arraybackslash}p{.25\linewidth}>{\raggedright\arraybackslash}X@{}}
\toprule
\textbf{Scheme} & \textbf{Our Result} & \textbf{Earlier Results}\\
\midrule
\grouphead{badred}{\PC\ fails.}{$C_N(T)\ge\exp(aN/(1+T))$ for large $N$ on uniform meshes (\cref{thm:fail}).}\\\addlinespace[2.8pt]
Finite differences, $\theta=0$
& Band edge $\Omega_e=2$\newline (\cref{prop:theta})
& Failure for D--D \cite{IZ99}. Control norm at least $c\exp(\sqrt N)$  \cite{Mic02}.\\\addlinespace[4pt]
$P_1$ elements, $\theta=1/6$
& Band edge $\Omega_e=\sqrt{12}$\newline (\cref{prop:theta})
& Failure for D--D \cite{IZ99}. Recovery with two boundary terms on suitable meshes \cite{EMZ16}.\\\addlinespace[2.8pt]
$\theta$-scheme, $0\le\theta<1/4$
& $\Omega_e=2/\sqrt{1-4\theta}$\newline (\cref{prop:theta})
& Failure without filtering and recovery with two grids \cite{LM08}.\\\addlinespace[4pt]
$P_k$ elements with consistent mass, and spectral elements
& $|\Delta|>1$ for all large $\Omega$\newline (\cref{thm:mass}\ref{mass:a})
& Failure and recovery by filtering for $k=2$ with the consistent mass \cite{MZ12}. Dispersion relations \cite{Ain04,AW09,AW10} and mass lumping \cite{CJT94}.\\\addlinespace[4pt]
\grouphead{okgreen}{\PC\ holds with $c_*=1$.}{The bound \eqref{eq:main-obs} holds with $c_N=1$ on every mesh (\cref{thm:pos}).}\\\addlinespace[3pt]
Box scheme, $\theta=1/4$\newline (mixed FEM, ORFD)
& $c_g=1+\Omega^2/4$\newline (\cref{prop:theta})
& Two boundary terms for D--D \cite{CM06,Erv10}. The velocity for D--N \cite{LG20}.\\\addlinespace[4pt]
Gauss collocation with\newline $k$ stages
& $c_*=1$ for every $k$\newline (\cref{prop:gauss})
& Dispersion and solvability \cite{FMR06,MRS14}.\\\addlinespace[4pt]
$P_k$ elements, mass computed with $k$ Gauss points
& $c_*=1$ for every $k$\newline (\cref{thm:mass}\ref{mass:b})
& We know of no earlier estimate for $k\ge2$.\\
\bottomrule
\end{tabularx}
\end{table}

\subsection{The \texorpdfstring{$\theta$}{theta}-scheme}\label{sec:theta}
For $\theta\ge0$ we consider the following discretization on a uniform mesh \cite{LM08},
\begin{equation}\label{eq:theta-scheme}
\ddot w_j+\theta\,(\ddot w_{j+1}-2\ddot w_j+\ddot w_{j-1})
=\frac{w_{j+1}-2w_j+w_{j-1}}{h^2},\qquad j=1,\dots,N .
\end{equation}
This represents finite differences for $\theta=0$, $P_1$ finite elements for $\theta=1/6$, and the box scheme (also known as the order-reduction finite difference scheme \cite{LG20}) for $\theta=1/4$. These are the linear elements with the mass computed at the endpoints of each element, exactly, and at its midpoint. To write the scheme on one cell, we put $v_j=\dot w_j$ and take $p_j=(w_{j+1}-w_j)/h$ as an interior unknown. The equations of the cell are
\begin{equation}\label{eq:theta-cell}
\begin{aligned}
h_j\,\dot p_j&=v_{j+1}-v_j,\\
u_{j+1}-u_j&=\frac{h_j}{2}\left(\dot v_j+\dot v_{j+1}\right),\\
\frac{u_j+u_{j+1}}{2}&=p_j+\left(\frac14-\theta\right)h_j\left(\dot v_{j+1}-\dot v_j\right).
\end{aligned}
\end{equation}
The first two equations discretize $\dot u=v'$ and $\dot v=u'$ in \eqref{eq:system}, and the third one connects $p_j$ with the values of $u$ at the two ends. For the box scheme $p_j$ is their mean. We now recover \eqref{eq:theta-scheme} on a uniform mesh. The last two equations determine $u_j$ from cell $j$ and also from cell $j-1$,
\begin{align*}
u_j&=\frac{w_{j+1}-w_j}{h}-h\left(\left(\frac12-\theta\right)\ddot w_j+\theta\,\ddot w_{j+1}\right),\\
u_j&=\frac{w_j-w_{j-1}}{h}+h\left(\theta\,\ddot w_{j-1}+\left(\frac12-\theta\right)\ddot w_j\right).
\end{align*}
Subtracting the two lines and dividing by $h$ gives \eqref{eq:theta-scheme}. The cell equations \eqref{eq:theta-cell} also define the scheme on nonuniform meshes. Under D--D we have $w_{N+1}=0$, and the equations of the last cell give the observation
\[
y=u_{N+1}=-\frac{w_N}{h_N}+\theta\,h_N\,\ddot w_N .
\]
For finite differences this is the difference quotient $-w_N/h_N$, which is also observed in \cite{IZ99}. For the box scheme the quotient alone is not enough, since its observability constant grows at least like $N^2$ on uniform meshes, and the estimates in \cite{CM06,Erv10} use a second term with $\dot w_N$. \Cref{thm:pos} needs only the single value $y$.

\begin{proposition}[\textbf{$\theta$-scheme}]\label{prop:theta}
For $0\le\theta\le1/4$ the cell \eqref{eq:theta-cell} is a nodal cell without trapped modes at real frequencies such that
\begin{equation}\label{eq:theta-cg}
\Delta(\Omega)=1-\frac{\Omega^2}{2\,(1+\theta\Omega^2)},\qquad
c_g(\Omega)=(1+\theta\Omega^2)\sqrt{1-\left(\frac14-\theta\right)\Omega^2},
\end{equation}
where the formula for $c_g$ holds for $|\Delta(\Omega)|<1$. In particular,
\begin{enumerate}[label=\textup{(\alph*)},leftmargin=*]
\item\label{theta:a} If $\theta<1/4$, then $\Omega_e=2/\sqrt{1-4\theta}$ is a band edge and \PC\ fails.
\item\label{theta:b} If $\theta=1/4$, then \PC\ holds with $c_*=1$.
\end{enumerate}
\end{proposition}

The proof of the proposition is presented in \cref{app:theta}. The band edge is $\Omega_e=2$ for finite differences and $\Omega_e=\sqrt{12}$ for $P_1$ elements, and it moves to infinity as $\theta$ tends to $1/4$. For $\theta=1/4$ there is no stop band, and the group velocity $c_g=1+\Omega^2/4$ is never smaller than the speed $1$ of the wave equation. For $\theta>1/4$ the cell equations have a solution that grows in time, and there is no energy as in \cref{def:nodal} (\cref{app:theta}).

\subsection{Gauss collocation in space}\label{sec:gauss}
In each cell we approximate $z$ by a polynomial of degree $k$ that satisfies $z'=K\dot z$ from \eqref{eq:system} at the $k$ Gauss nodes of the cell. This is the Gauss--Legendre Runge--Kutta method with $k$ stages \cite{FR06,MRS14}, applied in space. Let $c_1,\dots,c_k$ and $b_1,\dots,b_k$ be the Gauss nodes and weights on $[0,1]$. In the reference coordinate $\xi=(x-x_j)/h_j$ the equations of the cell are
\begin{equation}\label{eq:gauss-cell}
z(0)=z_j,\qquad z'(c_i)=h_jK\dot z(c_i),\quad i=1,\dots,k,\qquad z(1)=z_{j+1},
\end{equation}
where the prime denotes the derivative in $\xi$. So the polynomial starts at the left value, satisfies the equation at the nodes and ends at the right value. The interior unknowns are the stage values $z_{j+c_i}=z(c_i)$, which approximate $z$ at the points $x_j+c_ih_j$. Together with $z_j$ they determine the polynomial, so \eqref{eq:gauss-cell} has the form \eqref{eq:cell}. The energy density is the Gauss quadrature of $\frac12(u^2+v^2)$ over the cell,
\begin{equation}\label{eq:gauss-Q}
 Q(\mathbf s_j)=\frac12\sum_{i=1}^k b_i\left|z_{j+c_i}\right|^2 .
\end{equation}

\begin{proposition}[\textbf{Gauss collocation}]\label{prop:gauss}
For every $k\ge1$ the cell \eqref{eq:gauss-cell} is a nodal cell, and \PC\ holds with $c_*=1$.
\end{proposition}

The proof of the proposition is presented in \cref{app:gauss}.

\subsection{Finite elements and the quadrature of the mass}\label{sec:mass}
We now consider finite elements with polynomials of degree $k\ge1$ and show that the quadrature of the mass can decide whether \PC\ holds. Let $\mathbf w_j(t)\in\R^{k+1}$ contain the displacements at the nodes of element $j$, with the two ends listed first and last. Let $K_e$ be the exact stiffness matrix of the reference element $[0,1]$, and let $M_e$ be a symmetric mass matrix with
\begin{equation}\label{eq:element-mass}
\mathbf 1^\top M_e\mathbf 1=1,\qquad \mathbf 1=(1,\dots,1)^\top ,
\end{equation}
which holds for every quadrature whose weights add up to one. The equations are
\begin{equation}\label{eq:element}
h_j\,M_e\,\ddot{\mathbf w}_j+\frac{1}{h_j}\,K_e\,\mathbf w_j=\left(-u_j,\,0,\,\dots,\,0,\,u_{j+1}\right)^{\top} ,
\end{equation}
where $-u_j$ and $u_{j+1}$ are the forces at the two ends, and $v_j$ and $v_{j+1}$ are the first and last entries of $\dot{\mathbf w}_j$. If we add the equations of neighboring elements, the forces at the common node cancel, and we obtain the usual assembled scheme. For the space $\X$ we take the \defn{displacement solutions}, which are the solutions of \eqref{eq:output} that come from a continuous displacement that is a polynomial of degree at most $k$ in each element and vanishes at the fixed ends.

\begin{theorem}[\textbf{finite elements}]\label{thm:mass}
Consider the element \eqref{eq:element} with \eqref{eq:element-mass}.
\begin{enumerate}[label=\textup{(\alph*)},leftmargin=*]
\item\label{mass:a} Suppose that $M_e$ is positive definite, and let $\Lambda_e$ be the largest eigenvalue of $K_e\mathbf w=\Lambda M_e\mathbf w$. Then \eqref{eq:element} gives a nodal cell, and
\[
|\Delta(\Omega)|>1\qquad\text{for every }\Omega>\sqrt{\Lambda_e}\text{ without a trapped mode at }i\Omega .
\]
In particular, \PC\ fails.
\item\label{mass:b} Suppose that $M_e$ is computed with $k$ Gauss points. Then \eqref{eq:element} gives a nodal cell with the same transfer matrix as Gauss collocation with $k$ stages, and \PC\ holds with $c_*=1$.
\end{enumerate}
\end{theorem}

The proof of the theorem is presented in \cref{sec:proof-mass}. The equivalence with Gauss collocation in part \ref{mass:b} is analogous to a result of Hulme for first-order ordinary differential equations \cite[Section~4]{Hul72}. Part \ref{mass:a} says that no wave propagates above the highest frequency of the free reference element. It covers the consistent mass and the mass of spectral elements, which is lumped with $k+1$ Gauss--Lobatto points \cite{AW09}. For $P_2$ elements we have $\Lambda_e=60$ with the consistent mass and $\Lambda_e=24$ for spectral elements. A suitable convex combination of the two reduces the dispersion error at low frequencies \cite{AW10}, but the stop band remains. So \PC\ can only hold if $\mathbf w^\top M_e\mathbf w=0$ for some $\mathbf w\ne0$. With $k$ Gauss points this is the case, because a nonzero polynomial of degree $k$ can vanish at all these points, and \PC\ holds at every degree by part \ref{mass:b}. Although $M_e$ is then only positive semidefinite, the assembled mass matrix is positive definite, because a continuous $\dot w$ that vanishes at $x=0$ and at all Gauss points is zero. So the scheme is an ordinary differential equation for the displacement values. The estimate \eqref{eq:main-obs} is for the energy $E_h$ that the scheme conserves. On uniform meshes the exact energy of $w$ can be larger by a factor that grows like $N^2$, because the Gauss points do not see a velocity that changes its sign from node to node.

\subsection{Observations with both inequalities}\label{sec:observations}
The box scheme, Gauss collocation and the finite elements with the mass computed with $k$ Gauss points satisfy \eqref{eq:main-obs} with the single value $y$. By \cref{thm:reverse}\ref{reverse:a} the reverse inequality \eqref{eq:reverse} is not uniform for this observation. We obtain both inequalities if we observe the values whose squares add up to $2\,Q_N$. Indeed, $Q$ is nonnegative and $c_N=1$ for these schemes, so \cref{thm:reverse}\ref{reverse:b} applies on $M$-regular meshes for every $T>2$. By \eqref{eq:gauss-Q} we have
\[
 2\,Q_N=\sum_{i=1}^k b_i\left(|u_{N+c_i}|^2+|v_{N+c_i}|^2\right) ,
\]
so we observe $u$ and $v$ at the $k$ Gauss nodes of the last cell with the weights $\sqrt{b_i}$. For the finite elements these are the values of $\partial_xw$ and $\dot w$ at the nodes. The box scheme is the case $k=1$, and its only node is the midpoint. For its displacement solutions under D--D we have $w_{N+1}=0$, and the two observed values are
\[
 u_{N+1/2}=\frac{u_N+u_{N+1}}{2}=-\frac{w_N}{h_N},\qquad
 v_{N+1/2}=\frac{v_N+v_{N+1}}{2}=\frac{\dot w_N}{2} .
\]
On uniform meshes these are the two terms in \cite[Theorems~4.1 and~4.2]{CM06}. Ervedoza \cite[Theorem~1.2]{Erv10} proved both inequalities on $M$-regular meshes, where he observes $w/h$ and $\dot w$ at the first interior node.

\section{Proofs}\label{sec:proofs}

We first prove a few common results that we use throughout the proofs of the theorems. The central one is \cref{prop:noreflection}, which shows that a nodal cell satisfying \PC\ is free of reflections. Sections~\ref{sec:proof-positive} to~\ref{sec:proof-negative} prove \cref{thm:pos,thm:reverse,thm:fail} in this order. The first lemma is the energy identity of a single cell. The nodal energy flux in \eqref{eq:balance} is $uv$, and for $z^{(r)}=(u^{(r)},v^{(r)})\in\C^2$, $r=1,2$, it extends to
\begin{equation}\label{eq:fluxform}
\mathcal{F}(z^{(1)},z^{(2)})=\frac12\left(\overline{u^{(1)}}\,v^{(2)}+\overline{v^{(1)}}\,u^{(2)}\right)=\frac12(z^{(1)})^*Kz^{(2)},
\end{equation}
where $K$ is the matrix in \eqref{eq:consistent}. In particular, $\mathcal{F}(z,z)=\re(\bar u\,v)$.
In the same way we write $Q(\mathbf s^{(1)},\mathbf s^{(2)})$ for the Hermitian form of the energy, so that $Q(\mathbf s,\mathbf s)=Q(\mathbf s)$.

\begin{lemma}\label{lem:identity}
Consider a nodal cell. For $r=1,2$, let $\mathbf s^{(r)}$ be a cell state at $\zeta^{(r)}$ with endpoint values $z_j^{(r)}$ and $z_{j+1}^{(r)}$. Then
\begin{equation}\label{eq:identity}
\left(\overline{\zeta^{(1)}}+\zeta^{(2)}\right)\,Q(\mathbf s^{(1)},\mathbf s^{(2)})=\mathcal{F}(z_{j+1}^{(1)},z_{j+1}^{(2)})-\mathcal{F}(z_j^{(1)},z_j^{(2)}).
\end{equation}
\end{lemma}

\begin{proof}
The balance \eqref{eq:balance} is quadratic, so it also holds in polarized form for two solutions. We apply it to $\mathbf s^{(r)}e^{\zeta^{(r)}t/h_j}$, $r=1,2$, and set $t=0$.
\end{proof}

At $\zeta^{(1)}=\zeta^{(2)}=i\Omega$ the left side of \eqref{eq:identity} vanishes. Thus the cell preserves flux,
\begin{equation}\label{eq:fluxpreserved}
\Phi(i\Omega)^*K\Phi(i\Omega)=K.
\end{equation}
This identity holds wherever the transfer matrix is defined, that is, at every $i\Omega$ without a trapped mode. We now show that trapped modes exist only at finitely many $\zeta\in\C$. For a given left value $z_j$, the equation $(A+\zeta B)\mathbf s=0$ is a square linear system for the other $n-2$ entries of $\mathbf s$, and a trapped mode exists exactly when its determinant is zero. This determinant is a polynomial in $\zeta$, and it is not zero near $\zeta=0$ because the cell is consistent. So it has only finitely many zeros, and at every other $\zeta$ solving the system gives $\Phi(\zeta)$ as a rational function of $\zeta$.

\begin{lemma}\label{lem:normal}
Consider a nodal cell, and put $D=\operatorname{diag}(1,-1)$. Then
\begin{equation}\label{eq:parity}
\Phi(-\zeta)=D\,\Phi(\zeta)\,D,\qquad \det\Phi(\zeta)=1 .
\end{equation}
The half-trace $\Delta$ is a real, even rational function and satisfies
\begin{equation}\label{eq:Delta-expansion}
\Delta(\Omega)=1-\frac12\Omega^2+O(\Omega^4)
\qquad\text{as }\Omega\to0 .
\end{equation}
\end{lemma}

\begin{proof}
The real cell equations give a rational transfer matrix with real coefficients. Time reversal acts at either endpoint by $D$. Reversing a state at $\zeta$ with left value $z$ gives a state at $-\zeta$ with endpoints $Dz$ and $D\Phi(\zeta)z$. Hence $\Phi(-\zeta)D=D\Phi(\zeta)$, which is the first identity in \eqref{eq:parity}. For the second identity, taking determinants in \eqref{eq:fluxpreserved}
gives $|\det\Phi(i\Omega)|=1$. Since $\Phi$ has real coefficients, the first identity gives
\(
\overline{\det\Phi(i\Omega)}
=\det\Phi(-i\Omega)=\det\Phi(i\Omega).
\)
Thus $\det\Phi(i\Omega)=\pm1$. Since $\Phi(0)=I$,
the determinant is $1$ near zero and hence identically $1$
by rationality.

In the same way $\overline{\Phi(i\Omega)}=\Phi(-i\Omega)=D\Phi(i\Omega)D$, and taking the trace shows that $\Delta$ is real and even. Since the determinant is $1$ and the trace is $2\Delta$, the expansion \eqref{eq:consistent} gives
\(
2\left(1-\Delta(\Omega)\right)=\det\left(\Phi(i\Omega)-I\right)=\det\left(i\Omega K+O(\Omega^2)\right)=\Omega^2+O(\Omega^3),
\)
and the remainder is $O(\Omega^4)$ because $\Delta$ is even. This proves \eqref{eq:Delta-expansion}.
\end{proof}

\begin{lemma}\label{lem:slope}
Consider a nodal cell. Let $\Omega_0\neq0$ be real such that there is no trapped mode at $i\Omega_0$ and $|\Delta(\Omega_0)|\le1$.
\begin{enumerate}[label=\textup{(\alph*)},leftmargin=*]
\item\label{slope:a} If $\Phi(i\Omega_0)\ne\pm I$, then $\Delta'(\Omega_0)\neq0$. In particular the group velocity \eqref{eq:cg} is well defined, and $\Delta$ crosses the value $1$ or $-1$ at every band edge, with a stop band on one side and $|\Delta|<1$ on the other.
\item\label{slope:b} If $\Phi(i\Omega_0)=\pm I$, then $|\Delta(\Omega)|<1$ on both sides near $\Omega_0$.
\end{enumerate}
\end{lemma}

\begin{proof}
By assumption there is no trapped mode at $i\Omega_0$, and trapped modes exist only at finitely many $\zeta$. So we can choose a neighborhood of $\Omega_0$ that is small enough that there is no trapped mode at $i\Omega$ for any $\Omega$ in it. In the whole proof we take $\Omega$ in this neighborhood. By \eqref{eq:parity} the diagonal entries of $\Phi(i\Omega)$ are real and the off-diagonal entries are imaginary, so the matrix
\[
\hat\Phi(\Omega)=G_0^{-1}\Phi(i\Omega)G_0,\qquad G_0=\begin{pmatrix}1&0\\0&i\end{pmatrix},
\]
is real, with determinant $1$ and trace $2\Delta(\Omega)$. Fix $x\in\C^2$. There is no trapped mode at $i\Omega_0$ or at $i\Omega$, so at each of these points there is exactly one cell state with the left value $G_0x$. We call them $\mathbf s_0$ and $\mathbf s$. Their right values are $G_0\hat\Phi(\Omega_0)x$ and $G_0\hat\Phi(\Omega)x$.
We apply \eqref{eq:identity} to this pair and use the flux preservation \eqref{eq:fluxpreserved} at $\Omega_0$. This gives
\[
i(\Omega-\Omega_0)\,Q(\mathbf s_0,\mathbf s)
=\frac i2\,x^*\hat\Phi(\Omega_0)^\top J\left(\hat\Phi(\Omega)-\hat\Phi(\Omega_0)\right)x ,\qquad
J=\begin{pmatrix}0&1\\-1&0\end{pmatrix},
\]
where we used $G_0^*KG_0=iJ$. We divide by $i(\Omega-\Omega_0)$ and let $\Omega\to\Omega_0$. Then
\begin{equation}\label{eq:P-positive}
Q(\mathbf s_0)=x^*\mathcal P x,\qquad
\mathcal P=\frac12\,\hat\Phi(\Omega_0)^\top J\,\hat\Phi'(\Omega_0).
\end{equation}
By \eqref{eq:positivity}, $x^*\mathcal P x>0$ for every nonzero complex $x$, so the real matrix $\mathcal P$ is symmetric and positive definite. We now use $\mathcal P$ to compute the slope $\Delta'(\Omega_0)=\frac12\tr\hat\Phi'(\Omega_0)$. Since $\det\hat\Phi(\Omega_0)=1$, we have $\hat\Phi(\Omega_0)^\top J=J\hat\Phi(\Omega_0)^{-1}$, and \eqref{eq:P-positive} gives $\hat\Phi'(\Omega_0)=-2\hat\Phi(\Omega_0)J\mathcal P$. The trace of $J\mathcal P$ is zero because $J$ is skew-symmetric and $\mathcal P$ is symmetric. Hence
\[
\Delta'(\Omega_0)=-\tr\left(\hat\Phi(\Omega_0)J\mathcal P\right)=-\tr(\mathcal M\mathcal P),\qquad
\mathcal M=\left(\hat\Phi(\Omega_0)-\Delta(\Omega_0)I\right)J .
\]
The matrix $\hat\Phi(\Omega_0)-\Delta(\Omega_0)I$ has trace zero, so $\mathcal M$ is symmetric, and $\det\mathcal M=1-\Delta(\Omega_0)^2\ge0$. Hence $\mathcal M$ is semidefinite. If $\Delta'(\Omega_0)=0$, then the semidefinite matrix $\mathcal P^{1/2}\mathcal M\mathcal P^{1/2}$ has the trace $\tr(\mathcal M\mathcal P)=0$ and therefore vanishes, and so $\mathcal M=0$. In that case $\hat\Phi(\Omega_0)=\Delta(\Omega_0)I$, and since the determinant is $1$, we get $\Phi(i\Omega_0)=\pm I$. This is excluded in \ref{slope:a}, so $\Delta'(\Omega_0)\ne0$. If $|\Delta(\Omega_0)|<1$, then $\Phi(i\Omega_0)\ne\pm I$, so the group velocity \eqref{eq:cg} is well defined. At a band edge $\Omega_e$ we have $|\Delta(\Omega_e)|=1$ and $\Phi(i\Omega_e)\ne\pm I$, and $\Omega_e\ne0$ because $\Phi(0)=I$. So the slope is not zero there, and $\Delta$ crosses the value $1$ or $-1$.

In \ref{slope:b} we have $\Phi(i\Omega_0)=\sigma I$ with $\sigma\in\{-1,1\}$. Then $\hat\Phi(\Omega_0)=\sigma I$ and $\Delta(\Omega_0)=\sigma$, so $\mathcal M=0$ and the slope $\Delta'(\Omega_0)$ is zero. The behavior of $\Delta$ near $\Omega_0$ is therefore decided by the second-order term. Put $\delta=\Omega-\Omega_0$. Since $\hat\Phi'(\Omega_0)=-2\sigma J\mathcal P$, we have $\sigma\hat\Phi(\Omega)=I-2\delta J\mathcal P+O(\delta^2)$, and hence $\det(I-\sigma\hat\Phi(\Omega))=4\delta^2\det\mathcal P+O(\delta^3)$. The matrix $\sigma\hat\Phi(\Omega)$ has determinant $1$ and trace $2\sigma\Delta(\Omega)$, so the left side is equal to $2\left(1-\sigma\Delta(\Omega)\right)$. The right side is positive for small $\delta\ne0$, and therefore $|\Delta(\Omega)|<1$ on both sides near $\Omega_0$.
\end{proof}

We now turn to the cells that satisfy \PC\ and show that they do not reflect waves. Every solution of \eqref{eq:system} can be decomposed into two \emph{traveling waves}, which move in opposite directions. For the values at a node this decomposition is
\[
z=a_+e_++a_-e_-,\qquad e_\pm=(1,\pm1)^\top,\qquad \mathcal F(e_\pm,e_\pm)=\pm1 ,
\]
where the index is the sign of the flux. So the two waves carry energy in opposite directions. In a general cell they mix, and this is a reflection inside the mesh. The next proposition excludes it under \PC.

\begin{proposition}[\textbf{no reflection}]\label{prop:noreflection}
Consider a nodal cell satisfying \PC. Then the cell transmits the two traveling waves $e_+$ and $e_-$ independently. There is a real polynomial $P$ with $P(0)=1$ and all zeros in the open left half-plane such that the function
\begin{equation}\label{eq:R}
R(\zeta)=\frac{P(\zeta)}{P(-\zeta)}
\end{equation}
determines both transmission factors through
\begin{equation}\label{eq:noreflection}
\Phi(\zeta)\,e_+=R(\zeta)\,e_+,\qquad\Phi(\zeta)\,e_-=R(-\zeta)\,e_-.
\end{equation}
\end{proposition}

\begin{proof}
The idea of the proof is to follow the eigenvector of $\Phi(\zeta)$ with positive flux over the whole complex plane and to show that it is always $e_+$. We first find the parameters $\zeta$ at which this eigenvector is well defined. Since $\det\Phi(\zeta)=1$ by \cref{lem:normal}, the eigenvalues of $\Phi(\zeta)$ are $\mu$ and $1/\mu$, and they are distinct unless $(\tr\Phi(\zeta))^2=4$. We therefore exclude the set
\[
\mathcal E=\left\{\zeta\in\C\ :\ \text{the cell has a trapped mode at }\zeta\right\}\cup\left\{\zeta\in\C\ :\ (\tr\Phi(\zeta))^2=4\right\} .
\]
It contains $0$ because $\Phi(0)=I$, and it is finite, because trapped modes exist only at finitely many $\zeta$ and the rational function $\tr\Phi$ is not constant by \eqref{eq:Delta-expansion}. For $\zeta\notin\mathcal E$ we now compare the fluxes of the two eigenvectors. Away from the imaginary axis their signs come from the energy. Let $\re\zeta\ne0$, let $z$ be an eigenvector of $\Phi(\zeta)$ with the eigenvalue $\mu$, and let $\mathbf s$ be the cell state with left value $z$. Its right value is $\Phi(\zeta)z=\mu z$, so \eqref{eq:identity} with $\mathbf s$ for both states gives
\begin{equation}\label{eq:growth}
2\re\zeta\;Q(\mathbf s)=(|\mu|^2-1)\,\mathcal F(z,z) .
\end{equation}
We have $Q(\mathbf s)>0$ by \eqref{eq:positivity}, so the left side is nonzero and $|\mu|\ne1$. Since the two eigenvalues are $\mu$ and $1/\mu$, the factor $|\mu|^2-1$ is positive for one of them and negative for the other. So for $\re\zeta\ne0$ one eigenvector has positive flux and the other one has negative flux. It remains to consider $\zeta=i\Omega\notin\mathcal E$. Here \PC\ gives $|\Delta(\Omega)|<1$, so the two eigenvalues $\Delta(\Omega)\pm i\sqrt{1-\Delta(\Omega)^2}$ are distinct and both have modulus one. By \eqref{eq:fluxpreserved} their eigenvectors are orthogonal with respect to $\mathcal F$. Since $K$ has one positive and one negative eigenvalue, again one eigenvector has positive flux and the other one has negative flux.

So at every $\zeta\notin\mathcal E$ the matrix $\Phi(\zeta)$ has exactly one eigenvector with positive flux, up to a factor. Let $z=a_+e_++a_-e_-$ be this eigenvector. Its flux $|a_+|^2-|a_-|^2$ is positive, so $|a_-|<|a_+|$ and we can scale it to
\[
z=e_++\rho(\zeta)\,e_-,\qquad \rho(\zeta)=\frac{a_-}{a_+},\qquad |\rho(\zeta)|<1 .
\]
We have to show that $\rho(\zeta)=0$. The eigenvalue of this eigenvector is simple, so near each point of $\C\setminus\mathcal E$ the eigenvector can be chosen analytic in $\zeta$, and by continuity its flux stays positive nearby, also across the imaginary axis. The quotient $\rho(\zeta)$ does not depend on this choice, so $\rho$ is analytic on $\C\setminus\mathcal E$. Since $\rho$ is bounded, its singularities at the finitely many points of $\mathcal E$ are removable \cite[Theorem~V.1.2]{Con78}. So $\rho$ extends to a bounded analytic function on the whole complex plane, and by Liouville's theorem \cite[Theorem~IV.3.4]{Con78} it is constant. To find the constant we let $\zeta\to0$. By \eqref{eq:consistent} the matrix $\Phi(\zeta)$ has the same eigenvectors as
\[
\frac{\Phi(\zeta)-I}{\zeta}=K+O(\zeta),
\]
so $e_++\rho e_-$ is an eigenvector of $K$. The eigenvectors of $K$ are the multiples of $e_+$ and $e_-$, and hence $\rho=0$. Since $\rho$ is the amplitude of the reflected part, the cell does not reflect the wave $e_+$. Therefore $\Phi(\zeta)e_+=R(\zeta)e_+$, where $R$ is a real rational function with $R(0)=1$, because the entries of $\Phi(\zeta)$ are real rational functions and $\Phi(0)=I$. Since $De_+=e_-$, the first identity in \eqref{eq:parity} gives $\Phi(\zeta)e_-=D\Phi(-\zeta)e_+=R(-\zeta)e_-$. This proves \eqref{eq:noreflection}. So the eigenvalues of $\Phi(\zeta)$ are $R(\zeta)$ and $R(-\zeta)$, and their product is the determinant, which is $1$ by \eqref{eq:parity}. Hence
\begin{equation}\label{eq:R-reciprocal}
R(\zeta)R(-\zeta)=1 .
\end{equation}
This relation determines the form of $R$. We write $R=P/P_1$ in lowest terms with real polynomials and $P(0)=P_1(0)=1$. By \eqref{eq:R-reciprocal},
\[
\frac{P_1(\zeta)}{P(\zeta)}=R(-\zeta)=\frac{P(-\zeta)}{P_1(-\zeta)} .
\]
Both fractions are in lowest terms and have the value $1$ at $\zeta=0$, so $P_1(\zeta)=P(-\zeta)$, which is \eqref{eq:R}. It remains to locate the zeros of $P$, which are the zeros of $R$. For $\re\zeta>0$ outside $\mathcal E$, \eqref{eq:growth} with $z=e_+$ and $\mu=R(\zeta)$ gives $|R(\zeta)|^2-1=2\re\zeta\,Q(\mathbf s)>0$. So $|R(\zeta)|>1$ there, and by continuity $R$ has no zero with $\re\zeta>0$. On the imaginary axis $R$ has no pole because there is no trapped mode, and by \eqref{eq:R-reciprocal} it has no zero there. So all zeros of $P$ lie in the open left half-plane.
\end{proof}

At a real frequency $\Omega$, $R(-i\Omega)$ is the complex conjugate of $R(i\Omega)$, because $R$ has real coefficients. So \eqref{eq:R-reciprocal} gives $|R(i\Omega)|=1$, and the cell only changes the phases of the two traveling waves. The next lemma describes this change by one phase function $\varphi$, which we then use for the modes on every mesh.

\begin{lemma}\label{lem:phase}
Consider a nodal cell satisfying \PC. There is a real-valued odd function $\varphi\in C^\infty(\R)$ such that
\begin{equation}\label{eq:rotation}
\Phi(i\Omega)=\begin{pmatrix}\cos\varphi(\Omega)&i\sin\varphi(\Omega)\\ i\sin\varphi(\Omega)&\cos\varphi(\Omega)\end{pmatrix},\qquad \Delta(\Omega)=\cos\varphi(\Omega) .
\end{equation}
Its derivative $\varphi'$ is positive and even, with $\varphi'(0)=1$, and both $\varphi'(\Omega)$ and $\varphi''(\Omega)$ tend to zero as $\Omega\to\pm\infty$. Moreover,
\begin{equation}\label{eq:cg-phase}
c_g(\Omega)=\frac{1}{\varphi'(\Omega)}\quad\text{wherever }|\Delta(\Omega)|<1,\qquad
c_*=\frac{1}{\sup_{\Omega\in\R}\varphi'(\Omega)}\in(0,1] .
\end{equation}
\end{lemma}

\begin{proof}
By \cref{prop:noreflection} the polynomial $P$ has real coefficients and no zeros on the imaginary axis. So $P(-i\Omega)$ is the complex conjugate of $P(i\Omega)$, and
\[
 R(i\Omega)=\frac{P(i\Omega)}{P(-i\Omega)}
 =\frac{P(i\Omega)}{\overline{P(i\Omega)}}
 =e^{i\varphi(\Omega)},\qquad
 \varphi(\Omega)=2\arg P(i\Omega),
\]
where the argument is chosen continuously with $\varphi(0)=0$. Since $P(i\Omega)$ is never zero, $\varphi\in C^\infty(\R)$. We now write $\Phi(i\Omega)$ with this phase. By \eqref{eq:noreflection} and $Ke_\pm=\pm e_\pm$ we have
\[
\Phi(i\Omega)e_\pm=R(\pm i\Omega)e_\pm=e^{\pm i\varphi(\Omega)}e_\pm=\left(\cos\varphi(\Omega)\,I+i\sin\varphi(\Omega)\,K\right)e_\pm .
\]
Since $e_+$ and $e_-$ form a basis, the matrices on the left and on the right are equal. This is \eqref{eq:rotation}, and half of the trace is $\Delta(\Omega)=\cos\varphi(\Omega)$. Let $r_m$ be the zeros of $P$, counted with multiplicity. They satisfy $\re r_m<0$, so
\[
P(i\Omega)=C\prod_m\left(i\Omega-r_m\right),\qquad
\frac{\dd}{\dd\Omega}\arg\left(i\Omega-r_m\right)=\frac{-\re r_m}{|i\Omega-r_m|^2}>0 ,
\]
with a real constant $C$. By \eqref{eq:consistent} we also have $R(i\Omega)=1+i\Omega+O(\Omega^2)$. With $\varphi(\Omega)=2\arg P(i\Omega)$ this gives
\begin{equation}\label{eq:phase-derivative}
 \varphi'(\Omega)=2\sum_m\frac{-\re r_m}{|i\Omega-r_m|^2}>0,
 \qquad \varphi'(0)=1 .
\end{equation}
So $\varphi'$ is positive. It is also even, because the zeros $r_m$ are real or come in conjugate pairs, and hence $\varphi$ is odd. The formula also shows that $\varphi'$ and $\varphi''$ tend to zero as $\Omega\to\pm\infty$, so both are bounded. With $\Delta=\cos\varphi$, \eqref{eq:cg} gives $c_g=|\sin\varphi|/|\varphi'\sin\varphi|=1/\varphi'$ wherever $|\Delta|<1$. Since $\varphi$ is strictly increasing, the points with $|\Delta|=1$ are isolated, so by continuity of $\varphi'$ we obtain the formula for $c_*$. Since $\varphi'$ is bounded and $\varphi'(0)=1$, we have $0<c_*\le1$.
\end{proof}

\Cref{lem:phase} describes one cell and can be extended to the full mesh with mesh sizes $\{h_j\}_{j=0}^N$. A wave of frequency $\omega$ has the scaled frequency $\omega h_j$ in cell $j$, and adding the phases of the cells gives
\begin{equation}\label{eq:mesh-phase}
\varphi_h(\omega)=\sum_{j=0}^{N}\varphi(\omega h_j),\qquad
\varphi_h'(\omega)=\sum_{j=0}^{N}h_j\,\varphi'(\omega h_j) .
\end{equation}
A \textbf{mode} with the frequency $\omega\in\R$ is a nonzero complex solution of \eqref{eq:output} of the form $X e^{i\omega t}$, where $X=(\mathbf s_0,\dots,\mathbf s_N)$ contains the states of all cells and does not depend on $t$. The next lemma uses $\varphi_h$ to describe the modes.

\begin{lemma}\label{lem:modes}
Consider a nodal cell satisfying \PC\ on an arbitrary mesh.
\begin{enumerate}[label=\textup{(\alph*)},leftmargin=*]
\item\label{modes:a} The system \eqref{eq:output} has a mode with the frequency $\omega\in\R$ if and only if
\begin{equation}\label{eq:freq}
 \varphi_h(\omega)\in\pi(\mathbb Z+\beta),\qquad
 \beta=\begin{cases}
  0 & \text{for D--D},\\
  \frac12 & \text{for D--N}.
 \end{cases}
\end{equation}
This mode is unique up to a complex factor.
\item\label{modes:b} The energy $E_h$ and the standard boundary observation $y(t)$ of this mode satisfy
\begin{equation}\label{eq:weights}
|y(t)|^2=\frac{2}{\varphi_h'(\omega)}\,E_h\ge2c_N\,E_h\qquad\text{for all }t\in\R .
\end{equation}
\item\label{modes:c} Any two distinct frequencies $\omega_1$ and $\omega_2$ in \ref{modes:a} satisfy
\begin{equation}\label{eq:gap}
|\omega_1-\omega_2|\ge\pi c_N .
\end{equation}
\end{enumerate}
\end{lemma}

\begin{proof}
In a mode with the frequency $\omega$, the state of cell $j$ is a cell state at $i\omega h_j$, so $z_{j+1}=\Phi(i\omega h_j)z_j$. The left boundary condition gives $z_0=(\alpha,0)^\top$. By \eqref{eq:rotation} all these matrices are combinations of $I$ and $K$, so they commute and their phases add. Hence
\begin{equation}\label{eq:mode-z}
 z_j=\left(\cos\vartheta_j\,I+i\sin\vartheta_j\,K\right)z_0
 =\alpha\begin{pmatrix}\cos\vartheta_j\\ i\sin\vartheta_j\end{pmatrix},\qquad
 \vartheta_j=\sum_{r=0}^{j-1}\varphi(\omega h_r).
\end{equation}
There is no trapped mode at a real frequency, so $z_0$ determines the states of all cells. So $\alpha\ne0$ for every mode, and the mode is unique up to this factor. At the right end we have $\vartheta_{N+1}=\varphi_h(\omega)$, and the boundary condition is $\cos\varphi_h(\omega)=0$ for D--N and $\sin\varphi_h(\omega)=0$ for D--D. This is \eqref{eq:freq}. Conversely, if \eqref{eq:freq} holds, then \eqref{eq:mode-z} with $\alpha=1$ gives a mode. This proves \ref{modes:a}.

To compute the energy we apply \eqref{eq:identity} to two cell states $\mathbf s$ and $\tilde{\mathbf s}$ at $i\Omega$ and $i\tilde\Omega$ with the same left value $z$. With $\delta=\varphi(\tilde\Omega)-\varphi(\Omega)$ and \eqref{eq:rotation} this gives
\[
 i(\tilde\Omega-\Omega)\,Q(\mathbf s,\tilde{\mathbf s})
 =\frac12\,z^*\left(\Phi(i\Omega)^*K\Phi(i\tilde\Omega)-K\right)z
 =\frac12\left(\cos\delta-1\right)z^*Kz+\frac i2\sin\delta\,|z|^2 .
\]
We divide by $i(\tilde\Omega-\Omega)$ and let $\tilde\Omega\to\Omega$. Then $\tilde{\mathbf s}\to\mathbf s$, and we obtain $Q(\mathbf s)=\frac12\varphi'(\Omega)|z|^2$. In cell $j$ we have $\Omega=\omega h_j$, and by \eqref{eq:mode-z} all nodal values have the norm $|\alpha|$. Hence
\begin{equation}\label{eq:mode-cell}
 Q_j=\frac{|\alpha|^2}{2}\varphi'(\omega h_j),\qquad
 E_h=\sum_{j=0}^Nh_jQ_j=\frac{|\alpha|^2}{2}\varphi_h'(\omega).
\end{equation}
At the right end one component of $z_{N+1}$ is zero and the other one is the observation. So $|y(t)|=|\alpha|$, and \eqref{eq:mode-cell} gives the equality in \eqref{eq:weights}. For the inequality we compare $\varphi_h'$ with $c_N$. By \eqref{eq:cg-phase} the sum in \eqref{eq:cN} is $\varphi_h'(\omega)$. The frequencies left out in \eqref{eq:cN} have $|\Delta(\omega h_j)|=1$ in some cell. They are isolated and $\varphi_h'$ is continuous, so
\begin{equation}\label{eq:cN-phase}
\frac1{c_N}=\sup_{\omega\in\R}\varphi_h'(\omega) .
\end{equation}
Hence $1/\varphi_h'(\omega)\ge c_N$, which proves \ref{modes:b}. For \ref{modes:c} we use that $\varphi_h$ is strictly increasing. So its values at $\omega_1$ and $\omega_2$ are distinct points of $\pi(\mathbb Z+\beta)$, and they differ by at least $\pi$. By \eqref{eq:cN-phase} the slope of $\varphi_h$ is at most $1/c_N$, and we obtain
\[
 \pi\le|\varphi_h(\omega_1)-\varphi_h(\omega_2)|
 \le \frac1{c_N}\,|\omega_1-\omega_2| .
\]
\end{proof}

The energy is positive on $\X$, so it defines an inner product on the complexification $\X_{\C}$ of $\X$. It is also conserved, so the time derivative is a skew-Hermitian map on $\X_{\C}$. Its eigenvectors are the modes in $\X_{\C}$, and by the spectral theorem they give an orthonormal basis $X_\ell e^{i\omega_\ell t}$. We write $a_\ell$ for the coefficients of a solution in this basis, so its energy is $E_h=\sum_\ell|a_\ell|^2$. The next lemma bounds how much the modes can cancel each other at the boundary.

\begin{lemma}\label{lem:sums}
Consider a nodal cell satisfying \PC\ on an arbitrary mesh. Let $y=C\,\mathbf s_N$ with a real matrix $C$, and let $y_\ell$ be the observation of $X_\ell$. Then every solution in $\X_{\C}$ with the coefficients $a_\ell$ satisfies, for every $T>0$,
\begin{equation}\label{eq:last-cell}
 \left|\int_0^T|y(t)|^2\,\dd t-T\sum_\ell|a_\ell|^2\,|y_\ell|^2\right|
 \le\frac{2}{c_N}\sum_\ell|a_\ell|^2\,|y_\ell|^2 .
\end{equation}
\end{lemma}

\begin{proof}
We use an inequality of Montgomery and Vaughan \cite[Corollary~2]{MV74}. It is of the same type as Ingham's inequality, which is often used for such problems (see for example \cite{CM06}), and its constants are explicit. For frequencies $\omega_\ell$ separated by at least $\gamma>0$ and complex numbers $b_\ell$ it gives
\begin{equation}\label{eq:MV}
 \left|\int_0^T\left|\sum_\ell b_\ell e^{i\omega_\ell t}\right|^2\dd t
       -T\sum_\ell |b_\ell|^2\right|
 \le\frac{2\pi}{\gamma}\sum_\ell|b_\ell|^2 .
\end{equation}
By \cref{lem:modes}\ref{modes:a} each frequency has only one mode up to a factor. So the frequencies $\omega_\ell$ are distinct, and by \eqref{eq:gap} we can take $\gamma=\pi c_N$, which gives $2\pi/\gamma=2/c_N$. We apply \eqref{eq:MV} to each component of $y(t)=\sum_\ell a_\ell y_\ell\,e^{i\omega_\ell t}$ and add the results.
\end{proof}

\subsection{Proof of Theorem~\ref{thm:pos} (uniform observability)}\label{sec:proof-positive}
We first prove the bounds on $c_N$, then we obtain the observability inequality from \cref{lem:modes,lem:sums}, and finally we combine the slowest modes to show that the observation time is sharp. The cell widths add up to one, so $\varphi_h'(\omega)$ in \eqref{eq:mesh-phase} is a weighted mean of the values $\varphi'(\omega h_j)$. By \cref{lem:phase} these values are at most $1/c_*$, and they are equal to $1$ at $\omega=0$. Hence $0<c_*\le c_N\le1$ follows from \eqref{eq:cN-phase} and
\[
 1=\varphi_h'(0)\le\sup_{\omega\in\R}\varphi_h'(\omega)=\frac1{c_N}\le\frac1{c_*} .
\]
For the observability inequality we use that every mode is visible at the boundary and that the modes cannot cancel each other for a long time. The part $a_\ell X_\ell e^{i\omega_\ell t}$ of a solution is a mode with the energy $|a_\ell|^2$, so \eqref{eq:weights} gives $|a_\ell|^2|y_\ell|^2\ge2c_N|a_\ell|^2$. For $T>2/c_N$ we therefore obtain \eqref{eq:main-obs} from \cref{lem:sums},
\[
 \int_0^T|y(t)|^2\,\dd t
 \ge \left(T-\frac{2}{c_N}\right)\sum_\ell|a_\ell|^2\,|y_\ell|^2
 \ge 2\,(c_NT-2)\,E_h .
\]

Assume \ref{ass:modes} and consider meshes with $\max\{h_j\}_{j=0}^N\to0$ and $c_N\to c$ as $N\to\infty$, where $c\ge c_*>0$. For $0<T<2/c$ we construct solutions with $E_h=1$ whose observation is almost zero on $(0,T)$ by combining modes whose frequencies are as close to each other as \eqref{eq:gap} allows. The frequencies in \eqref{eq:freq} are closest where $\varphi_h$ is steepest, so we look near a point $\widehat\omega_N\ge0$ where $\varphi_h'$ attains the supremum $1/c_N$ in \eqref{eq:cN-phase}. Such a point exists because $\varphi'$ tends to zero at infinity by \cref{lem:phase},
\begin{equation}\label{eq:slow-window}
 \left|\varphi_h'(\omega)-\frac1{c_N}\right|
 \le|\omega-\widehat\omega_N|\,\sup_{\R}|\varphi_h''|
 \le|\omega-\widehat\omega_N|\,\max\{h_j\}_{j=0}^N\,\sup_{\R}|\varphi''| ,
\end{equation}
and hence $\varphi_h'$ tends to $1/c$ uniformly within every fixed distance of $\widehat\omega_N$. From this region we take $p+1$ neighboring modes, where $p\ge1$ is fixed. Let $\omega_{N,0}<\dots<\omega_{N,p}$ be the first $p+1$ frequencies in \eqref{eq:freq} that are larger than $\widehat\omega_N$. They are positive, so these modes belong to $\X_{\C}$ by \ref{ass:modes}. By \eqref{eq:slow-window} we have $\varphi_h'\ge1/(2c)$ on the interval from $\widehat\omega_N$ to $\widehat\omega_N+2\pi c(p+1)$ for large $N$. So $\varphi_h$ grows by at least $\pi(p+1)$ there, and the interval contains all $p+1$ frequencies. From one frequency to the next $\varphi_h$ grows by $\pi$, and its slope tends to $1/c$ uniformly on this interval. Let $y_{N,m}$ be the observation of the mode with the frequency $\omega_{N,m}$, normalized by $E_h=1$. With \eqref{eq:weights} we obtain
\begin{equation}\label{eq:slow-modes}
 \omega_{N,m}-\omega_{N,0}\to\pi c\,m,\qquad
 |y_{N,m}|^2=\frac{2}{\varphi_h'(\omega_{N,m})}\to2c,\qquad m=0,\dots,p .
\end{equation}
We combine these modes with coefficients $b_0,\dots,b_{p}$ that satisfy $\sum_m|b_m|^2=1$, so the solution has $E_h=1$. We choose the phases of the modes such that $y_{N,m}>0$. A common factor $e^{i\omega_{N,0}t}$ does not change the modulus of the observation $y_N$, so \eqref{eq:slow-modes} gives, uniformly on $[0,T]$,
\begin{equation}\label{eq:slow-limit}
 |y_N(t)|=\left|\sum_{m=0}^{p} b_m\,y_{N,m}\,e^{i\omega_{N,m}t}\right|\to\sqrt{2c}\,|g(t)|,\qquad
 g(t)=\sum_{m=0}^{p} b_m\,e^{i\pi cmt} .
\end{equation}
It remains to choose the coefficients such that $g$ is small on $(0,T)$. Consider the function with the period $2/c$ that is $0$ on $(0,T)$ and $1$ on $(T,2/c)$. It is square integrable, so the partial sums of its Fourier series converge to it in $L^2(0,2/c)$. Hence the $L^2$ norm of these sums tends to zero on $(0,T)$, but on the whole period it tends to a positive number because $T<2/c$. We take a partial sum with sufficiently many terms, normalize it, and multiply it by a power of $e^{i\pi ct}$ so that its exponents start at zero, which does not change its modulus. So for every $\varepsilon>0$ we obtain a function $g$ as in \eqref{eq:slow-limit} with $\int_0^T|g(t)|^2\,\dd t\le\varepsilon$. Here and in the following proofs we use complex solutions. They satisfy \eqref{eq:obs} and \eqref{eq:reverse} with the same constants, because both sides add over the real and imaginary parts. Since $\varepsilon$ is arbitrary, $C_N(T)\to\infty$ now follows from \eqref{eq:obs}, \eqref{eq:slow-limit} and
\[
 \frac1{C_N(T)}\le\int_0^T|y_N(t)|^2\,\dd t\to2c\int_0^T|g(t)|^2\,\dd t\le2c\,\varepsilon .
\]

\subsection{Proof of Theorem~\ref{thm:reverse} (reverse inequality)}\label{sec:proof-reverse}
We first prove part \ref{reverse:a} by considering the observation of the mode with the highest frequency, and then part \ref{reverse:b}, where we show that the energy density of the last cell is bounded from both sides. By \eqref{eq:phase-derivative} the positive function $\varphi'(\Omega)$ decays like $\Omega^{-2}$, so there are constants $0<d_1\le d_2$, which depend only on the cell, such that
\begin{equation}\label{eq:phase-size}
 \frac{d_1}{(1+|\Omega|)^2}\le\varphi'(\Omega)\le\frac{d_2}{(1+|\Omega|)^2}\qquad\text{for all }\Omega\in\R .
\end{equation}

For part \ref{reverse:a} let $\omega>0$ be the largest frequency in \eqref{eq:freq}. It exists for large $N$, because $\varphi_h$ increases to the finite limit $(N+1)\varphi_\infty$, where $\varphi_\infty=\lim_{\Omega\to\infty}\varphi(\Omega)$. Beyond $\omega$ the function $\varphi_h$ grows by at most $\pi$, so \eqref{eq:phase-size} gives
\begin{equation}\label{eq:last-root}
 \pi\ge\sum_{j=0}^N\left(\varphi_\infty-\varphi(\omega h_j)\right)
 \ge\sum_{j=0}^N\int_{\omega h_j}^\infty\frac{d_1\,\dd\xi}{(1+\xi)^2}
 =d_1\sum_{j=0}^N\frac{1}{1+\omega h_j} .
\end{equation}
This bound shows that $\omega$ is large and that $\varphi_h'(\omega)$ is small. Since the cell widths add up to one, the Cauchy--Schwarz inequality and \eqref{eq:phase-size} give
\begin{align*}
 (N+1)^2&\le\sum_{j=0}^N(1+\omega h_j)\,\sum_{j=0}^N\frac{1}{1+\omega h_j}\le\frac{\pi}{d_1}\,(N+1+\omega) ,\\
 \omega\,\varphi_h'(\omega)&=\sum_{j=0}^N\omega h_j\,\varphi'(\omega h_j)\le d_2\sum_{j=0}^N\frac{1}{1+\omega h_j}\le\frac{\pi d_2}{d_1} .
\end{align*}
By the first line $\omega\ge d_1(N+1)^2/(2\pi)$ for large $N$. With the second line and \eqref{eq:weights}, the observation of the mode with the frequency $\omega$ and $E_h=1$ satisfies
\[
 |y(t)|^2=\frac{2}{\varphi_h'(\omega)}\ge\frac{2d_1}{\pi d_2}\,\omega\ge d_0\,N^2,\qquad d_0=\frac{d_1^2}{\pi^2d_2} .
\]
Since $\omega>0$, this mode belongs to $\X_{\C}$ by \ref{ass:modes}, and the integral over $(0,T)$ gives \eqref{eq:reverse-fails}. How large $N$ must be depends only on the cell.

For part \ref{reverse:b} we begin with one mode with the frequency $\omega$ on an $M$-regular mesh. Dividing the two formulas in \eqref{eq:mode-cell}, we obtain
\[
 \frac{Q_N}{E_h}=\frac{\varphi'(\omega h_N)}{\sum_{j=0}^Nh_j\,\varphi'(\omega h_j)} .
\]
By \eqref{eq:cg-phase} and the continuity of $\varphi'$, the number $\rho_M$ in \eqref{eq:rhoM} satisfies
\[
 \rho_M=\sup\left\{\frac{\varphi'(s\Omega)}{\varphi'(\Omega)}\ :\ \Omega\in\R,\ \frac1M\le s\le M\right\}
 \quad\xRightarrow{\ \eqref{eq:phase-size}\ }\quad
 \rho_M\le\frac{M^2d_2}{d_1}<\infty .
\]
Both $h_j/h_N$ and $h_N/h_j$ lie in $[1/M,M]$, and the cell widths add up to one, so
\begin{equation}\label{eq:mode-last}
 \frac{1}{\rho_M}\,\varphi'(\omega h_N)\le\varphi'(\omega h_j)\le\rho_M\,\varphi'(\omega h_N)
 \qquad\text{and}\qquad
 \frac{1}{\rho_M}\,E_h\le Q_N\le\rho_M\,E_h .
\end{equation}
For a solution with the coefficients $a_\ell$ we use \cref{lem:sums}. Since $Q$ is nonnegative, we can write $Q(\mathbf s)=|C\mathbf s|^2$ with a real matrix $C$, and then the observation $y=C\,\mathbf s_N$ satisfies $|y(t)|^2=Q_N(t)$. The part $a_\ell X_\ell e^{i\omega_\ell t}$ of the solution is a mode with the energy $|a_\ell|^2$, so \eqref{eq:mode-last} gives
\[
 \frac{1}{\rho_M}\,|a_\ell|^2\le|a_\ell|^2|y_\ell|^2\le\rho_M\,|a_\ell|^2 .
\]
We add these inequalities over $\ell$, insert them into \eqref{eq:last-cell} and multiply by $2$. This gives \eqref{eq:cell-obs}, where the lower bound for $T<2/c_N$ is trivial because its left side is negative.

\subsection{Proof of Theorem~\ref{thm:fail} (lack of uniform observability)}\label{sec:proof-negative}
At the frequency where \PC\ begins to fail, we find either a solution that does not reach the observed boundary or a band edge, near which we can combine many modes that almost cancel each other at the boundary. Since the cell equations are real and $\Delta$ is even, we only consider $\Omega>0$. Let $\Omega_e$ be the infimum of all $\Omega>0$ with a trapped mode at $i\Omega$ or with $|\Delta(\Omega)|>1$. By consistency there is no trapped mode near $\Omega=0$, and $|\Delta|\le1$ there by \eqref{eq:Delta-expansion}, so $\Omega_e>0$. We first suppose that there is a trapped mode at $i\Omega_e$, and we call its right value $z_*$. On a uniform mesh every cell has this trapped mode at the frequency $\omega=\Omega_e/h$. We construct a solution with this frequency by choosing a cell state at $i\Omega_e$ in each cell, such that neighboring cells agree at their common node. In cell $0$ we take the trapped mode. Its left value $z_0=0$ satisfies the boundary condition, and its right value is $z_1=z_*$. In cell $1$ we need a second cell state that starts with $z_*$ and ends with zero. Then we can choose the zero state in all other cells, and the nodal values are
\[
 z_0=0,\qquad z_1=z_*,\qquad z_2=\dots=z_{N+1}=0 .
\]
If a trapped mode at $i\Omega_e$ has the right value $z_*=0$, we use this one, and the second state is the zero state. So from now on we assume that $z_*\ne0$ for every trapped mode at $i\Omega_e$. We obtain the second state as a limit. By the definition of $\Omega_e$, for every $\Omega$ with $0<\Omega<\Omega_e$ there is no trapped mode at $i\Omega$ and $|\Delta(\Omega)|\le1$. The two eigenvalues of $\Phi(i\Omega)$ have the product $1$ by \eqref{eq:parity} and the sum $2\Delta(\Omega)\in[-2,2]$, so both have modulus $1$. We take the cell state at $i\Omega$ whose left value is an eigenvector and scale it to norm $1$. It satisfies
\[
 z_{j+1}=\mu\,z_j,\qquad |\mu|=1,\qquad |\mathbf s|=1 .
\]
As $\Omega$ approaches $\Omega_e$, a subsequence of the cell states $\mathbf s$ and the numbers $\mu$ converges to a cell state at $i\Omega_e$ with the same three properties. We apply \eqref{eq:identity} to the trapped mode, first with itself and then with the limit. Both states are at $i\Omega_e$ and the trapped mode has the left value zero, so we obtain
\[
 \mathcal F(z_*,z_*)=0\qquad\text{and}\qquad\mathcal F(z_*,z_{j+1})=0 .
\]
Since $z_*\ne0$, only the multiples $c$ of $z_*$ satisfy $\mathcal F(z_*,c)=0$. So the right value of the limit is a multiple of $z_*$, and by $z_{j+1}=\mu z_j$ its left value is one too. The left value is not zero, because otherwise the limit would be a trapped mode with the right value zero. Hence we can scale the limit such that it starts with $z_*$ and ends with $\mu z_*$. We subtract $\mu$ times the trapped mode and obtain the second state, written as pairs of left and right values,
\[
 (z_*,\mu z_*)-\mu\,(0,z_*)=(z_*,0) .
\]
For $N\ge2$ the solution vanishes in the last cell, so $y=0$. Its frequency $\omega=(N+1)\Omega_e$ is positive, so it is in $\X_{\C}$ by \ref{ass:modes} and has positive energy. Hence $C_N(T)=\infty$.

Now suppose that there is no trapped mode at $i\Omega_e$. Then $\Delta$ is continuous there, $|\Delta(\Omega_e)|=1$, and there are frequencies arbitrarily close to $\Omega_e$ with $|\Delta|>1$. By \cref{lem:slope}, $\Omega_e$ is a band edge with $\Delta'(\Omega_e)\ne0$. We put $\sigma=\Delta(\Omega_e)\in\{-1,1\}$ and take the uniform mesh with $h=1/(N+1)$. Since $\Delta'$ is continuous, we have $|\Delta'|\ge\frac12|\Delta'(\Omega_e)|$ on an interval $[\Omega_e-\varepsilon,\Omega_e]$ with $0<\varepsilon\le\Omega_e/2$. So there is a $\delta_0\in(0,\pi)$, which depends only on the cell, such that for $\ell\pi h\le\delta_0$ the equation
\[
 \Delta(\Omega_\ell)=\sigma\cos(\ell\pi h),\qquad \ell=1,2,\dots,
\]
has exactly one solution $\Omega_\ell$ in this interval. The mean value theorem gives
\begin{equation}\label{eq:edge-window}
 |\Omega_\ell-\Omega_e|\le\frac{2\,|\Delta(\Omega_\ell)-\Delta(\Omega_e)|}{|\Delta'(\Omega_e)|}\le L\,(\ell\pi h)^2,\qquad L=\frac{1}{|\Delta'(\Omega_e)|} .
\end{equation} We now show that the numbers $\Omega_\ell$ give modes. The matrix $\Phi(i\Omega_\ell)$ has the determinant $1$ and the trace $2\sigma\cos(\ell\pi h)$, so it has the two different eigenvalues $\sigma e^{\pm i\ell\pi h}$. Since $(N+1)h=1$, both have the same power $N+1$, and hence
\[
 \Phi(i\Omega_\ell)^{N+1}=\sigma^{N+1}(-1)^\ell\,I .
\]
We start with $z_0=(1,0)^\top$, which satisfies $v_0=0$. At the frequency $\omega=\Omega_\ell/h$ we obtain $z_{N+1}=\sigma^{N+1}(-1)^\ell z_0$, so $v_{N+1}=0$, and this is a mode for D--D. For D--N we use that $u_{N+1}$ is real by \eqref{eq:parity} and has different signs at $\Omega_\ell$ and $\Omega_{\ell+1}$. So it is zero at a frequency between them, and this is a mode for D--N. Hence for every $\delta\in(0,\delta_0]$ there are at least $\delta/(\pi h)-2$ modes whose frequencies satisfy
\[
 \left|\omega-\frac{\Omega_e}{h}\right|\le\frac{L\delta^2}{h} .
\]
These frequencies are at least $\Omega_e/(2h)>0$, so these modes are in $\X_{\C}$ by \ref{ass:modes}. It remains to bound the observation of one mode by its energy. The cell states at $i\Omega$ with $|\mathbf s|=1$ and $\Omega_e/2\le\Omega\le\Omega_e$ form a compact set, and $Q$ is positive on it by \eqref{eq:positivity}. So there is a constant $\Gamma>0$, which depends only on the cell and on $C$, such that
\begin{equation}\label{eq:edge-observation}
 |y(t)|^2=|C\,\mathbf s_N|^2\le\Gamma\,Q_N\le\frac{\Gamma}{h}\,E_h .
\end{equation}

Next, we combine $p$ of the modes near the band edge that we found above. Their frequencies $\omega_1,\dots,\omega_p$ are all different, and the numbers $\nu_\ell=\omega_\ell-\Omega_e/h$ satisfy $|\nu_\ell|\le L\delta^2/h$. We normalize the modes by $E_h=1$ and denote their observations at $t=0$ by $y_\ell$. Since modes with different frequencies are orthogonal, their combination with coefficients $b_\ell$, where $\sum_\ell|b_\ell|^2=1$, also has $E_h=1$, and its observation is
\[
 y(t)=e^{i\Omega_et/h}\sum_{\ell=1}^pb_\ell\,y_\ell\,e^{i\nu_\ell t} .
\]
The first factor has modulus $1$, so we only need to estimate the sum. If $C$ has $d$ rows and we take $p=dm+1$ modes, we can choose the coefficients such that the first $m$ Taylor coefficients of the sum at $t=0$ vanish, that is,
\[
 \sum_{\ell=1}^pb_\ell\,y_\ell\,\nu_\ell^r=0,\qquad r=0,\dots,m-1 .
\]
These are $dm$ homogeneous linear equations for the $p$ unknowns $b_\ell$, so they have a nonzero solution, and we scale it such that $\sum_\ell|b_\ell|^2=1$. This extends the argument in \cite[Section~4]{LM08}, where two neighboring modes are combined. Then only the Taylor remainder after degree $m-1$ is left. By $m!\ge(m/e)^m$, \eqref{eq:edge-observation} and the Cauchy--Schwarz inequality, we obtain for $0\le t\le T$
\begin{equation}\label{eq:edge-remainder}
 |y(t)|\le\sum_{\ell=1}^p|b_\ell|\,|y_\ell|\,\frac{|\nu_\ell t|^m}{m!}
 \le\sqrt{\frac{\Gamma p}{h}}\left(\frac{eLT\delta^2}{hm}\right)^m .
\end{equation}
To have at least $p$ modes and to bound the quotient in the parentheses by $1/2$, take
\[
 a=\frac{1}{2\pi d}\min\left\{\delta_0,\ \frac{1}{8\pi eLd}\right\},\qquad \delta=\frac{2\pi d\,a}{1+T},\qquad m=\left\lfloor\frac{a(N+1)}{1+T}\right\rfloor .
\]
Then $p=dm+1\le\delta/(\pi h)-2$ for large $N$, so there are enough modes. As $N\to\infty$, we have $hm\to\delta/(2\pi d)$, and the quotient tends to $2\pi eLdT\delta<1/4$. Therefore, it is at most $1/2$ for large $N$, and \eqref{eq:edge-remainder} gives
\[
 \int_0^T|y(t)|^2\,\dd t\le\frac{T\,\Gamma p}{h}\,4^{-m}
 \qquad\text{and}\qquad
 C_N(T)\ge\frac{h}{T\,\Gamma p}\,4^m .
\]
Finally, $m\ge aN/(1+T)-1$, and $h/p$ is of order $N^{-2}$. Since $\ln4>1$, the lower bound for $C_N(T)$ is larger than $\exp(aN/(1+T))$ for all large $N$, and this proves \eqref{eq:main-fail}.

\section{Numerical experiments}\label{sec:numerics}
We consider the following six schemes on uniform meshes under D--N with the observation $y=v_{N+1}$.\footnote{The MATLAB code for all computations and figures is available at \url{https://github.com/AhmetKaanA/wave_BoundaryObservability}.}
\begin{itemize}[leftmargin=*]
\item \textbf{\PC\ fails.} Finite differences (FD), $P_1$ elements and spectral elements of degree~$3$.
\item \textbf{\PC\ holds.} The box scheme, Gauss collocation with two stages, and an element with $c_*<1$ that we define next.
\end{itemize}
All schemes in \cref{sec:known} that satisfy \PC\ have $c_*=1$, so the time in \cref{thm:pos} is $2/c_*=2$. To see the role of $c_*$, we consider the element \eqref{eq:element} with the matrices
\begin{equation}\label{eq:slow-cell}
M_e=\frac12\begin{pmatrix}1&1&0\\1&2&1\\0&1&1\end{pmatrix},\qquad
K_e=\begin{pmatrix}1&0&-1\\0&4&0\\-1&0&1\end{pmatrix},
\end{equation}
which we call the slow-wave cell. Here $\mathbf w_j$ contains the coefficients of the displacement in the basis $1-\xi$, $\sqrt{12}\,\xi(1-\xi)$, $\xi$, so its first and last entries are the values at the two ends, and $K_e$ is the exact stiffness matrix. In this basis the constant function $1$ has the coefficients $(1,0,1)^\top$, which replace $\mathbf 1$ in \eqref{eq:element-mass}. The mass matrix $M_e$ is positive semidefinite and gives the exact kinetic energy of a constant velocity, so the element is a nodal cell by the proof in \cref{sec:proof-mass}. Its transfer matrix multiplies $u\pm v$ by $R(\pm\zeta)$, and the argument of $R(i\Omega)$ gives the group velocity. We have
\begin{equation}\label{eq:slow-R}
R(\zeta)=\frac{1+\zeta/2+\zeta^2/4}{1-\zeta/2+\zeta^2/4},\qquad
c_g(\Omega)=\frac{\left(1-\Omega^2/4\right)^2+\Omega^2/4}{1+\Omega^2/4},\qquad
\frac{2}{c_*}\approx4.31 .
\end{equation}
A trapped mode at $i\Omega$ would need $1-\Omega^2/4+\Omega^4/16=0$, which has no real solution. Since $|R(i\Omega)|=1$, the condition \PC\ holds. The group velocity attains its minimum $c_*=2\sqrt3-3$ at only one frequency $\Omega>0$.

\begin{figure}[ht]
\centering
\includegraphics[width=\linewidth]{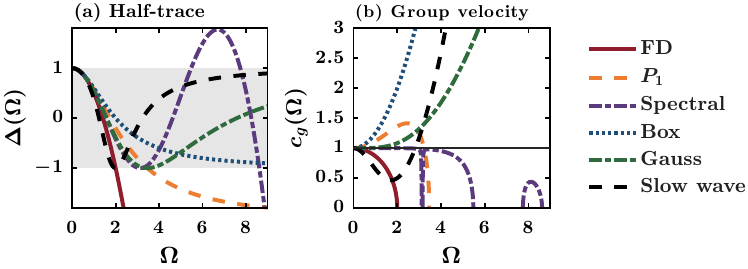}
\caption{(a) The half-trace $\Delta$ of \eqref{eq:Delta} and (b) the group velocity $c_g$ of \eqref{eq:cg} for the six schemes. The solid black line in (b) is the speed of the wave equation. The first stop band of the spectral elements, $3.113<\Omega<3.162$, is too narrow to be seen in (a).}\label{fig:dispersion}
\end{figure}

To compare the schemes we compute the observability constant $C_N(T)$ on the spaces $\X$ of \cref{sec:known}. Every solution is a sum of modes that are orthonormal in the energy. Let $a_\ell$ be its coefficients, $\omega_\ell$ the frequencies and $y_\ell$ the observations of the modes. Then
\begin{equation}\label{eq:gramian}
\begin{gathered}
E_h=\sum_\ell|a_\ell|^2,\quad 
\int_0^T|y|^2\,\dd t=\sum_{\ell,m}\overline{a_\ell}\,G_{\ell m}\,a_m,\quad 
G_{\ell m}=\overline{y_\ell}\,y_m\int_0^Te^{i(\omega_m-\omega_\ell)t}\,\dd t .
\end{gathered}
\end{equation}
The smallest eigenvalue of the observability Gramian $G$ is the smallest ratio of the second quantity to the first, so $C_N(T)=1/\lambda_{\min}(G)$. For the wave equation, d'Alembert's formula gives
\begin{equation}\label{eq:cont-constant}
\int_s^{s+2}|\dot w(1,t)|^2\,\dd t=4E\qquad\text{for every }s\ge0 .
\end{equation}
The interval $(0,T)$ contains $\lfloor T/2\rfloor$ intervals of length $2$, and there are solutions whose observation is zero in the remaining time. Hence $C(T)=1/(4\lfloor T/2\rfloor)$ for $T\ge2$, which is $1/8$ for $T=4$ and $T=5$.

\begin{figure}[ht]
\centering
\includegraphics[width=\linewidth]{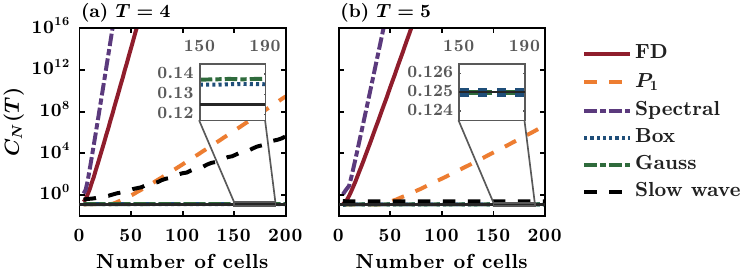}
\caption{The constant $C_N(T)=1/\lambda_{\min}(G)$ with $G$ of \eqref{eq:gramian} for the six schemes at (a) $T=4$ and (b) $T=5$. The solid black line is the value $1/8$ of the wave equation, which follows from \eqref{eq:cont-constant}.}\label{fig:observability}
\end{figure}

\Cref{fig:dispersion,fig:observability} show the two parts of the classification together. For the first three schemes $\Delta$ leaves $[-1,1]$ and the group velocity falls to zero. The constant $C_N(T)$ grows exponentially at both times (\cref{thm:fail}). For $P_1$ elements the growth starts only on fine meshes, so a computation on coarse meshes can miss it. For the last three schemes $\Delta$ only touches the values $\pm1$, and the minimal group velocity $c_*$ is positive. The box scheme and Gauss collocation stay close to the wave equation at both times. For the slow-wave cell only $T=5$ is longer than $2/c_*$, so it is uniformly observable at $T=5$ and not at $T=4$ (\cref{thm:pos}).

\subsection{Boundary feedback}\label{sec:feedback} 
\begin{figure}[ht]
\centering
\includegraphics[width=\linewidth]{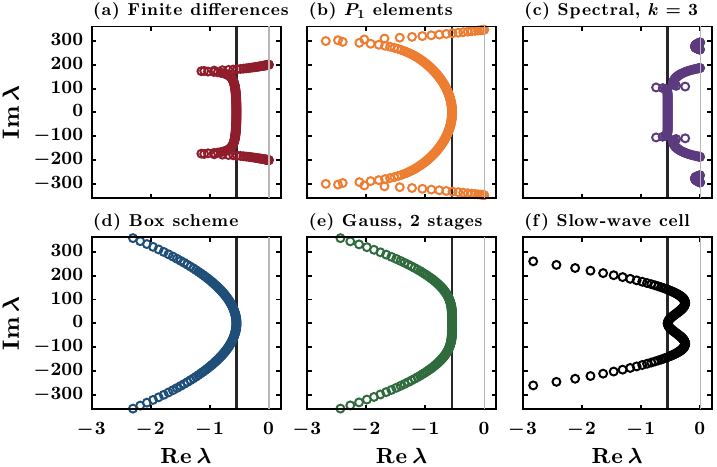}
\caption{Eigenvalues of the six schemes with the feedback \eqref{eq:feedback-h} in the shown window, on uniform meshes with about $200$ unknowns. The black line is $\operatorname{Re}\lambda=-\alpha$, which contains the eigenvalues \eqref{eq:cont-spectrum} of the continuous wave equation.}\label{fig:feedback-spectrum}
\end{figure}

Consider the control problem with
\begin{equation}\label{eq:control}
 w(0,t)=0,\quad w'(1,t)=f(t),\qquad\qquad v_0=0,\quad u_{N+1}=f,
\end{equation}
where observation can be fed back by taking $f(t)=-\frac12\,\dot w(1,t)$, and \eqref{eq:balance} gives
\begin{equation}\label{eq:feedback-h}
 u_{N+1}=-\frac12\,v_{N+1},\qquad
 \dot E_h=u_{N+1}v_{N+1}=-\frac12\,|v_{N+1}|^2 .
\end{equation}
The eigenvalues of the continuous system with this feedback lie on a vertical line,
\begin{equation}\label{eq:cont-spectrum}
 \lambda_k=-\alpha\pm i\left(k-\frac12\right)\pi,\quad k=1,2,\dots,\qquad
 \alpha=\frac12\ln3\approx0.549 ,
\end{equation}
so every mode decays at the same rate $\alpha$. In \cref{fig:feedback-spectrum} the first row shows the three schemes that are not uniformly observable, and the eigenvalues of the corresponding control problem approach the imaginary axis. The second row shows the three schemes that are uniformly observable, and their eigenvalues stay away from the imaginary axis in this example. Note that some modes of the slow-wave cell decay more slowly than those of the continuous problem, i.e., their eigenvalues are closer to the imaginary axis.

\section{Conclusion}\label{sec:conclusion}
We have shown that the propagation condition \PC, which is checked on one cell, decides whether a semi-discretization of the wave equation is uniformly observable from the boundary. If \PC\ holds, the scheme is uniformly observable on any mesh for every $T>2/c_*$. If also $Q$ is nonnegative, an observation of the energy of the last cell satisfies a uniform reverse inequality on regular meshes. If \PC\ fails and all modes of the scheme are considered, the observability constant grows at least exponentially on uniform meshes for any linear observation of the last cell. Gauss collocation satisfies \PC\ for every number of stages. Finite elements with the consistent mass and spectral elements do not satisfy it at any degree, but \PC\ holds for finite elements of degree $k$ if the mass is computed with $k$ Gauss points. Natural extensions of the same idea are to other equations, such as beam models, where related finite difference schemes are known to be uniformly observable \cite{AHO24,AOW23,OA23}, and to higher space dimensions \cite{CMM08,Mun26,Oze26}.

\appendix
\crefalias{section}{appendix}

\section{Proof of Proposition~\ref{prop:theta} (\texorpdfstring{$\theta$}{theta}-scheme)}\label{app:theta}
We check the three properties in \cref{def:nodal} and then read the band edge and the group velocity from the transfer matrix. The state $\mathbf s_j$ contains the values at the two ends and the interior unknown $p_j$, so \eqref{eq:theta-cell} has the form \eqref{eq:cell} with $n=5$. We take all solutions of \eqref{eq:output} for $\X$, so \ref{ass:modes} holds.
\begin{itemize}[leftmargin=*]
\item \textbf{Reversible.} The map $\Tr$ changes the sign of $v_j$ and $v_{j+1}$.
\item \textbf{Energy.} We write
\[
u_{j+1}v_{j+1}-u_jv_j=\frac{u_j+u_{j+1}}{2}\,(v_{j+1}-v_j)+(u_{j+1}-u_j)\,\frac{v_j+v_{j+1}}{2} .
\]
Inserting \eqref{eq:theta-cell} gives the balance \eqref{eq:balance} with
\[
Q(\mathbf s_j)=\frac12\,p_j^2+\frac18\,(v_j+v_{j+1})^2+\frac18\,(1-4\theta)\,(v_{j+1}-v_j)^2 .
\]
For $\theta\le1/4$ all three terms are nonnegative. If $Q$ vanishes on a cell state at $\zeta$, then $p_j=0$ and $v_j+v_{j+1}=0$, and the first equation in \eqref{eq:theta-cell} gives $v_{j+1}-v_j=\zeta p_j=0$. So $v_j=v_{j+1}=0$, and the other two equations give $u_j=u_{j+1}=0$. This is \eqref{eq:positivity}. The same argument applies to a solution of \eqref{eq:output} with zero energy, because the energy is conserved. So $E_h$ is positive on $\X$. Hence every solution is determined by its state at $t=0$, and $\X$ is finite dimensional.
\item \textbf{Consistent.} In a cell state at $\zeta$ we have $v_{j+1}=v_j+\zeta p_j$, and the other two equations become
\[
(1-\theta\zeta^2)\,p_j=u_j+\frac{\zeta}{2}\,v_j,\qquad
u_{j+1}=\left(1+\left(\frac12-\theta\right)\zeta^2\right)p_j+\frac{\zeta}{2}\,v_j .
\]
So the left values determine the cell state whenever $\theta\zeta^2\ne1$, and the right values are given by
\[
\Phi(\zeta)=\frac{1}{1-\theta\zeta^2}
\begin{pmatrix}
1+\left(\frac12-\theta\right)\zeta^2 & \zeta\left(1+\left(\frac14-\theta\right)\zeta^2\right)\\[0.4em]
\zeta & 1+\left(\frac12-\theta\right)\zeta^2
\end{pmatrix}
=I+\zeta K+O(\zeta^2) .
\]
\end{itemize}

So the cell is a nodal cell, and we now study $\Phi$ at $\zeta=i\Omega$. There the denominator $1+\theta\Omega^2$ is positive, so there is no trapped mode at a real frequency. Half of the trace at $\zeta=i\Omega$ is the function $\Delta$ in \eqref{eq:theta-cg}, and we have
\[
\Delta'(\Omega)=-\frac{\Omega}{(1+\theta\Omega^2)^2},\qquad
1-\Delta(\Omega)^2=\frac{\Omega^2}{(1+\theta\Omega^2)^2}\left(1-\left(\frac14-\theta\right)\Omega^2\right) .
\]
With \eqref{eq:cg} we obtain the formula for $c_g$. For $\theta=1/4$ the last factor is $1$, and for $\theta<1/4$ it is negative if and only if $|\Omega|>\Omega_e=2/\sqrt{1-4\theta}$. This proves \ref{theta:a} and \ref{theta:b}, where $\Omega_e$ is a band edge because the lower left entry of $\Phi(i\Omega_e)$ is not zero.

For $\theta>1/4$ the cell \eqref{eq:theta-cell} is not a nodal cell. To see this, we take $\zeta=2/\sqrt{4\theta-1}>0$. The values $v_j=1$, $v_{j+1}=-1$, $p_j=-2/\zeta$ and $u_j=u_{j+1}=0$ give a cell state $\mathbf s$ at $\zeta$, so $\mathbf s\,e^{\zeta t/h_j}$ is a solution of \eqref{eq:theta-cell} that grows in time. Since $u$ vanishes at both ends, every quadratic form $Q$ with the balance \eqref{eq:balance} is constant along this solution. This is only possible if $Q(\mathbf s)=0$, so no such $Q$ satisfies \eqref{eq:positivity}.

\section{Proof of Proposition~\ref{prop:gauss} (Gauss collocation)}\label{app:gauss}
The interior unknowns are the $k$ stage values $z_{j+c_i}$, so \eqref{eq:gauss-cell} has the form \eqref{eq:cell} with $n=2k+4$. We take all solutions of \eqref{eq:output} for $\X$, so \ref{ass:modes} holds. We write $z=(u,v)$ for the polynomial in \eqref{eq:gauss-cell} and use that the Gauss rule is exact for polynomials of degree up to $2k-1$.
\begin{itemize}[leftmargin=*]
\item \textbf{Reversible.} The map $\Tr$ changes the sign of $v$ at both ends and at the nodes.
\item \textbf{Energy.} The derivative of $uv$ has degree at most $2k-1$, by \eqref{eq:gauss-cell} 
\[
u_{j+1}v_{j+1}-u_jv_j=\sum_{i=1}^k b_i\,(u'v+uv')(c_i)=h_j\sum_{i=1}^k b_i\,(\dot v\,v+u\,\dot u)(c_i) ,
\]
which is the balance \eqref{eq:balance} for \eqref{eq:gauss-Q}. If $Q$ vanishes on a cell state at $\zeta$, then $z(c_i)=0$ at all nodes, because the weights are positive. The cell equations then give $z'(c_i)=\zeta Kz(c_i)=0$. So $z'$ has $k$ zeros and degree at most $k-1$, and hence $z'=0$. Therefore $z$ is constant and equal to zero, which proves \eqref{eq:positivity}. The same argument applies to a solution of \eqref{eq:output} with zero energy, so $E_h$ is positive on $\X$, and $\X$ is finite dimensional as in \cref{app:theta}.
\item \textbf{Consistent.} For a cell state at $\zeta=0$ the polynomial $z$ is constant and equal to $z_j$. So the linear system for the state with a given left value is invertible at $\zeta=0$. Its matrix is affine in $\zeta$, and hence near $\zeta=0$ we have $z=z_j+O(\zeta)$ and $z'=\zeta Kz_j+O(\zeta^2)$ at the nodes. Since $z'$ has degree at most $k-1$, this holds on $[0,1]$, and integrating gives \eqref{eq:consistent}.
\end{itemize}

So the cell is a nodal cell. For \PC\ and $c_*$ we consider complex polynomials $g$ of degree at most $k$ that satisfy, for some real $\Omega$,
\begin{equation}\label{eq:gauss-scalar}
g'(c_i)=i\Omega\,g(c_i),\qquad i=1,\dots,k .
\end{equation}
The polynomials $u+v$ and $u-v$ of a cell state at $i\Omega$ are of this type. At the nodes we have $u'=i\Omega v$ and $v'=i\Omega u$, and adding and subtracting these equations gives \eqref{eq:gauss-scalar} for $g=u+v$, and for $g=u-v$ with $-\Omega$ in place of $\Omega$. By \eqref{eq:gauss-scalar} we have $(|g|^2)'=2\re(\bar g\,g')=2\re(i\Omega|g|^2)=0$ at the nodes. Since $(|g|^2)'$ has degree at most $2k-1$, the Gauss rule shows that its integral over $[0,1]$ is zero, and hence
\begin{equation}\label{eq:gauss-ends}
|g(1)|=|g(0)| .
\end{equation}
The energy \eqref{eq:gauss-Q} contains the values of $|g|^2$ at the nodes. To estimate their weighted sum, we take a polynomial that has the same values at the nodes and an integral that we know,
\[
f(\xi)=\left(\left(\xi-\frac12\right)|g(\xi)|^2\right)'=|g(\xi)|^2+\left(\xi-\frac12\right)(|g(\xi)|^2)' .
\]
The last term vanishes at the nodes, and by \eqref{eq:gauss-ends} the integral of $f$ over $[0,1]$ is $\frac12|g(1)|^2+\frac12|g(0)|^2=|g(0)|^2$. The degree of $f$ is at most $2k$, and the coefficient $\lambda$ of $\xi^{2k}$ is nonnegative, as it is for $|g|^2$. So $f-\lambda\prod_i(\xi-c_i)^2$ has degree at most $2k-1$ and the same values at the nodes as $f$. The Gauss rule is exact for this polynomial,
\begin{equation}\label{eq:gauss-nodes}
\sum_{i=1}^k b_i\,|g(c_i)|^2=\int_0^1\left(f(\xi)-\lambda\prod_{i=1}^k(\xi-c_i)^2\right)\dd\xi\le\int_0^1f(\xi)\,\dd\xi=|g(0)|^2 .
\end{equation}
In particular, if $g(0)=0$, then $g$ also vanishes at the $k$ nodes, and hence $g=0$. We apply this to $u+v$ and $u-v$. If the left value of a cell state at $i\Omega$ is zero, then both polynomials are zero, so there is no trapped mode at a real frequency. If the left value is $e_+$, then $u-v$ vanishes at $\xi=0$, so $u=v$, and the right value is a multiple of $e_+$. By \eqref{eq:gauss-ends} the factor has modulus $1$. The same holds for $e_-$. So both eigenvalues of $\Phi(i\Omega)$ have modulus $1$, which gives $|\Delta(\Omega)|\le1$ and \PC.

For $c_*$ we use the phase function $\varphi$ of \cref{lem:phase}. For each real $\Omega$ let $\mathbf s(\Omega)$ be the cell state at $i\Omega$ with the left value $e_+$. Its polynomials are $u=v=g$, where $g$ satisfies \eqref{eq:gauss-scalar} with this $\Omega$ and $g(0)=1$. In the proof of \cref{lem:modes} we have shown that a cell state at $i\Omega$ with the left value $z_j$ has the energy $\frac12\varphi'(\Omega)|z_j|^2$, and here $|z_j|^2=2$. With \eqref{eq:gauss-Q} and \eqref{eq:gauss-nodes} we obtain
\[
\varphi'(\Omega)=Q(\mathbf s(\Omega))=\sum_{i=1}^k b_i\,|g(c_i)|^2\le1\qquad\text{for every }\Omega\in\R .
\]
Since $\varphi'(0)=1$, the supremum of $\varphi'$ is $1$, and \eqref{eq:cg-phase} gives $c_*=1$.

\section{Proof of Theorem~\ref{thm:mass} (finite elements)}\label{sec:proof-mass}
Let $w$ be the polynomial of degree at most $k$ on the reference element with the nodal values $\mathbf w_j$, and let $v=\dot w$, so that $v(0)=v_j$ and $v(1)=v_{j+1}$. As in \cref{sec:gauss}, the prime denotes the derivative in $\xi$, so $w'/h_j$ is the derivative of the displacement in $x$ and approximates $u$. We multiply \eqref{eq:element} by the nodal values $\mathbf q$ of any polynomial $q$ of degree at most $k$. The stiffness is exact, so $\mathbf q^\top K_e\mathbf w_j=\int_0^1w'q'\,\dd\xi$, and we obtain
\begin{equation}\label{eq:element-first}
h_j\,\mathbf q^\top M_e\ddot{\mathbf w}_j+\frac{1}{h_j}\int_0^1w'\,q'\,\dd\xi=u_{j+1}\,q(1)-u_j\,q(0) .
\end{equation}
The state of the cell consists of $u_j$, $u_{j+1}$, the $k+1$ coefficients of $v$ and the $k$ coefficients of $w'/h_j$. In a cell state at $\zeta$ the relation $v'=\dot w'$ and \eqref{eq:element-first} become
\begin{equation}\label{eq:element-state}
v'=\zeta\,\frac{w'}{h_j},\qquad
\zeta\,\mathbf q^\top M_e\dot{\mathbf w}_j+\int_0^1\frac{w'}{h_j}\,q'\,\dd\xi=u_{j+1}\,q(1)-u_j\,q(0) .
\end{equation}
So the element has the form \eqref{eq:cell} with $n=2k+3$. A mode with the frequency $\omega\ne0$ comes from the displacement $v/(i\omega)$, which is continuous and vanishes at the fixed ends. So its real part is a displacement solution, and \ref{ass:modes} holds.
\begin{itemize}[leftmargin=*]
\item \textbf{Reversible.} The map $\Tr$ changes the sign of $v$ and keeps the other entries.
\item \textbf{Energy.} For $q=v$ equation \eqref{eq:element-first} gives the balance \eqref{eq:balance} with
\[
Q(\mathbf s_j)=\frac12\,\dot{\mathbf w}_j^\top M_e\dot{\mathbf w}_j+\frac{1}{2h_j^2}\int_0^1(w')^2\,\dd\xi .
\]
The matrix $M_e$ is positive definite in part \ref{mass:a}. In part \ref{mass:b} it is only positive semidefinite, because the Gauss weights are positive but a nonzero polynomial can vanish at all $k$ nodes. In both cases the two terms of $Q$ are nonnegative. If $Q$ vanishes on a cell state at $\zeta$, then both terms are zero. So $w'=0$, and $v'=\zeta\,w'/h_j=0$ shows that $v$ is constant. By \eqref{eq:element-mass} the first term is then half the squared modulus of this constant, so $v=0$. Now \eqref{eq:element-state} gives $u_j=u_{j+1}=0$, which proves \eqref{eq:positivity}. The same argument applies to a displacement solution with zero energy, so $E_h$ is positive on $\X$, and $\X$ is finite dimensional as in \cref{app:theta}.
\item \textbf{Consistent.} In a cell state at $\zeta=0$ we have $v'=0$, so $v=v_j$, and the second equation in \eqref{eq:element-state} with $q=1$ gives $u_{j+1}=u_j$. So $\int_0^1(w'/h_j-u_j)\,q'\,\dd\xi=0$ for every $q$. Here $q'$ can be any polynomial of degree at most $k-1$, and $w'/h_j-u_j$ also has at most this degree, so $w'/h_j=u_j$. As in \cref{app:gauss}, the linear system for the state with a given left value is then invertible near $\zeta=0$, and we have $v=v_j+O(\zeta)$ and $w'/h_j=u_j+O(\zeta)$. Integrating the first equation in \eqref{eq:element-state} and taking $q=1$ in the second one, with \eqref{eq:element-mass} we obtain \eqref{eq:consistent} as
\[
v_{j+1}-v_j=\frac{\zeta}{h_j}\int_0^1w'\,\dd\xi=\zeta\,u_j+O(\zeta^2),\qquad
u_{j+1}-u_j=\zeta\,\mathbf 1^\top M_e\dot{\mathbf w}_j=\zeta\,v_j+O(\zeta^2) .
\]
\end{itemize}
So the element is a nodal cell in both parts. For part \ref{mass:a} let $\Omega>0$ be a frequency without a trapped mode at $i\Omega$ and with $|\Delta(\Omega)|\le1$. The two eigenvalues of $\Phi(i\Omega)$ have the product $1$ and the sum $2\Delta(\Omega)\in[-2,2]$, so both have modulus $1$. Let $\mu$ be one of them. We take a cell state at $i\Omega$ whose left value is an eigenvector, so $z_{j+1}=\mu z_j$ and
\[
u_{j+1}\,\overline{v_{j+1}}-u_j\,\overline{v_j}=\left(|\mu|^2-1\right)u_j\,\overline{v_j}=0 .
\]
At this frequency we have $\dot{\mathbf w}_j=(i\Omega/h_j)\,\mathbf w_j$, and \eqref{eq:element} becomes
\[
\left(K_e-\Omega^2M_e\right)\mathbf w_j=h_j\left(-u_j,\,0,\,\dots,\,0,\,u_{j+1}\right)^\top .
\]
We multiply from the left by $\overline{\mathbf w}_j^\top$, where the first and last entries of $\mathbf w_j$ are multiples of $v_j$ and $v_{j+1}$ with the same factor, so the right side is zero, and we obtain
\[
\overline{\mathbf w}_j^\top K_e\mathbf w_j=\Omega^2\,\overline{\mathbf w}_j^\top M_e\mathbf w_j .
\]
Here $\mathbf w_j\ne0$, since otherwise $u_j$ and $v_j$ would be zero too, and the left value would not be an eigenvector. So $\Omega^2$ is a Rayleigh quotient of $K_e\mathbf w=\Lambda M_e\mathbf w$, and hence $\Omega^2\le\Lambda_e$. For $\Omega>\sqrt{\Lambda_e}$ there is therefore a trapped mode at $i\Omega$ or $|\Delta(\Omega)|>1$. In both cases \PC\ fails.

In part \ref{mass:b} the mass is computed with the Gauss rule. The rule is also exact for $w'q'$, which has degree at most $2k-2$, so \eqref{eq:element-first} becomes
\begin{equation}\label{eq:poly-first}
\sum_{i=1}^k b_i\left(h_j\,\dot v(c_i)\,q(c_i)+\frac{1}{h_j}\,w'(c_i)\,q'(c_i)\right)=u_{j+1}\,q(1)-u_j\,q(0) .
\end{equation}
The polynomial $u$ in \eqref{eq:gauss-cell} starts at the left value $u_j$ and has degree at most $k$, while $w'/h_j$ has degree at most $k-1$. So let $u$ be the polynomial of degree at most $k$ with $u(0)=u_j$ and $u(c_i)=w'(c_i)/h_j$ for $i=1,\dots,k$. The Gauss rule is exact for $(uq)'$, which has degree at most $2k-1$, and we obtain
\[
\sum_{i=1}^k b_i\left(u'(c_i)\,q(c_i)+\frac{1}{h_j}\,w'(c_i)\,q'(c_i)\right)=u(1)\,q(1)-u_j\,q(0) .
\]
Subtracting this from \eqref{eq:poly-first}, we obtain
\[
\sum_{i=1}^k b_i\left(h_j\,\dot v(c_i)-u'(c_i)\right)q(c_i)=\left(u_{j+1}-u(1)\right)q(1) .
\]
We can choose the values of $q$ at the $k$ nodes and at $\xi=1$ freely. So this equation holds for all $q$ if and only if $u'(c_i)=h_j\dot v(c_i)$ at all nodes and $u(1)=u_{j+1}$. By $v'=\dot w'$ we also have $v'(c_i)=h_j\dot u(c_i)$ at all nodes. These are the equations \eqref{eq:gauss-cell} for $z=(u,v)$. Conversely, $u$ determines $w'/h_j$ by its values at the nodes, and $v'=\dot w'$ follows from the values at the nodes, because both sides have degree at most $k-1$. So the element and Gauss collocation have the same solutions in each cell. This also holds for the cell states at every $\zeta$. Hence the transfer matrices are equal, and \PC\ holds with $c_*=1$ by \cref{prop:gauss}. Since the Gauss rule is exact for $(w')^2$, the energy density of the element is also given by \eqref{eq:gauss-Q}.

{\small
\bibliographystyle{plainurl}
\bibliography{references}
}

\end{document}